\documentclass[12pt,reqno]{amsart}
\usepackage[T1]{fontenc}
\usepackage{amsmath}
\usepackage{amssymb}
\usepackage{amsthm}
\usepackage{enumitem}
\usepackage{hyperref}
\usepackage{tikz-cd}
\usetikzlibrary{patterns}
\usepackage{setspace}
\usepackage{comment}

\usepackage{soul}

\newcommand{\longtwoheadrightarrow}{\relbar\joinrel\twoheadrightarrow}

\if@dg@section
\def\sectionautorefname~{\S}

\fi

\newtheorem{theorem}{Theorem}[section]
\newtheorem{defn}[theorem]{Definition}

\newtheorem{prop}[theorem]{Proposition}
\newtheorem{rem}[theorem]{Remark}

\newenvironment{remark}{\begin{rem} \rm }{\end{rem}}
\newtheorem{ex}[theorem]{Example}

\newtheorem{lemma}[theorem]{Lemma}

\newtheorem{thm}[theorem]{Theorem}

\newcommand{\Z}{\mathbb{Z}}

\newcommand{\C}{\mathbb{C}}

\newcommand{\CC}{\mathcal{C}}

\newcommand{\rank}{\text{rank}}

\newcommand{\diag}{\operatorname{diag}}

\newcommand{\depth}{\operatorname{depth}}
\newcommand{\tr}{\operatorname{tr}}

\def\eqmap#1{\smash{\mathop{=}\limits^{#1}}}

\usetikzlibrary{matrix,arrows,decorations.pathmorphing}
\usepackage{tikz-cd}
\tikzset{commutative diagrams/.cd}

\usepackage{url}            % simple URL typesetting
\usepackage{booktabs}       % professional-quality tables
\usepackage{amsfonts}       % blackboard math symbols
\usepackage{nicefrac}       % compact symbols for 1/2, etc.
\usepackage{microtype}      % microtypography
\usepackage{lipsum}
\usepackage{graphicx}

\usepackage[utf8]{inputenc}
\usepackage{mathcomp}
\usepackage{mathtools}
\usepackage{amssymb}

\usepackage{tikz}

\usepackage{amsthm}

\usetikzlibrary{
  knots,
  hobby,
  celtic,
  decorations.pathreplacing,
  shapes.geometric,
  calc,
  braids
}

\usetikzlibrary{shapes}

\usepackage{float}
\usetikzlibrary{positioning}

\usepackage{amsmath,amssymb,amsfonts,epsfig}

\usepackage{adjustbox}

\tikzset{
  knot diagram/every strand/.append style={
    ultra thick,black
  },
  show curve controls/.style={
    postaction=decorate,
    decoration={show path construction,
      curveto code={
        \draw [blue, dashed]
        (\tikzinputsegmentfirst) -- (\tikzinputsegmentsupporta)
        node [at end, draw, solid, red, inner sep=2pt]{};
        \draw [blue, dashed]
        (\tikzinputsegmentsupportb) -- (\tikzinputsegmentlast)
        node [at start, draw, solid, red, inner sep=2pt]{}
        node [at end, fill, blue, ellipse, inner sep=2pt]{}
        ;
      }
    }
  },
  show curve endpoints/.style={
    postaction=decorate,
    decoration={show path construction,
      curveto code={
        \node [fill, blue, ellipse, inner sep=2pt] at (\tikzinputsegmentlast) {}
        ;
      }
    }
  }
}

\newcommand{\PP}{\mathbb{P}} % projective

\newcommand{\SL}{\textrm{SL}}  
\newcommand{\GL}{\textrm{GL}}  
\newcommand{\Id}{\textrm{Id}}  

\author{José Ignacio Cogolludo Agustín}
\address{Departamento de Matemáticas, Universidad de Zaragoza}
\email{\url{jicogo@unizar.es}}
\urladdr{\url{https://riemann.unizar.es/~jicogo/}}

\author{Vincent Florens}
\address{Laboratoire de Mathématiques et leurs applications, Université de 
Pau et des Pays de l’Adour}
\email{\url{vincent.florens@univ-pau.fr}}
\urladdr{\url{https://sites.google.com/view/vflorens/accueil}}

\author{Manousos Manouras}
\address{
Departamento de Matemáticas, Universidad Autónoma de Madrid}
\email{\url{manousos.manouras@uam.es}}
\urladdr{\url{https://www.researchgate.net/profile/Manousos-Manouras}}

\title{Finitely presented groups and Alexander polynomials of $\SL_2(\C)$-representations}
\begin{document}

\begin{abstract}
    We describe the structure of families of reducible non-abelian $\SL_2(\C)$-representations associated with a finitely presented group. We show that these families admit a geometric parametrization as a projective variety. Under certain conditions, the deformation space associated with a decomposable representation defines a projective space. We describe a finite stratification of this space and a lower semi-continuous (Reidemeister torsion) defect function on it. This phenomenon is trivial for knot groups, but not for general finitely presented groups as examples show.   
%    We give new divisibility results for the twisted Alexander polynomials associated with reducible representations of any finitely presented group. By these, we then establish general relations among them and explain, in geometric terms, why torsion invariants can vary discontinuously within reducible strata. In particular, we show that the variation of the Reidemeister torsion is controlled by a finite stratification of the reducible representation variety, on which the torsion is locally constant.
\end{abstract}

\maketitle
%\tableofcontents

\section{Introduction}

The twisted Alexander polynomial, introduced by Lin \cite{lin2001representations} and Wada \cite{wada1994twisted}; and later related to Reidemeister torsion by Kitano \cite{kitano1996twisted}, Kirk and Livingston \cite{kirklivingston1999twisted}, is by now a widely used invariant of finitely presented groups with a linear representation; we refer to \cite{friedl2011twisted} for a survey of the numerous applications to the topology of low dimensional manifolds.
 In \cite{cogolludoflorens2007twisted} the first two authors used it to exhibit an example of non-isomorphic fundamental groups of two plane complex curve complements.

For finitely presented groups, there is in general no canonical way to choose a representation permitting the resulting invariant to distinguish non-isomorphic groups, in contrast with (hyperbolic) knot theory, where Mostow rigidity provides a canonical choice: the discrete faithful holonomy representation of the knot group, unique up to conjugation. A natural approach is instead to consider a family of representations — for instance parametrized by the representation variety of the group — and to regard the collection of twisted Alexander polynomials over this family as the invariant.

In this paper, we focus on the representation variety of groups in $\SL_2(\C)$ and the behavior of the associated twisted Alexander invariants.
The space of irreducible representations has been extensively studied through character varieties, see for instance~\cite{culler1983varieties}. 
Various authors have studied representation and character varieties (mostly of 3-manifolds and link complements), and have dealt with spaces of reducible representations in order to study deformations into irreducible ones, and to understand the behavior of twisted Alexander polynomials associated with irreducible representations. 
See for example Heusener-Porti-Suarez--Peiro~\cite{heusener2001deformations, heusener2005deformations}, Bénard-Conway~\cite{benard2020multivariable}, or Kitano-Morifuji-Tran~\cite{kitano2020twistedtoruslinks}.  
%The Reidemeister torsion was shown to be constant on the character variety of torus links \cite{kitano2020twistedtoruslinks}, while it is non-constant for the figure-eight knot \cite{kitanoeight94}. See also \cite{benard21}. 

In the case of link complements, it is well known that the torsion of a reducible representation equals the product of the torsions of its one-dimensional constituents, and hence carries no more information than the abelian torsion, related to $G/G'$. We observe that this is in fact a consequence of the deficiency of link groups being equal to 1. For general finitely presented groups, this need no longer to hold: the torsion of a reducible representation may carry more information than the abelian torsion, and we show that it depends on~$G/G''$.

In Sections~\ref{sec:TwistedHomology} and~\ref{sec:twistedcc} we give the required definitions, constructions, and relevant 
notation for twisted homology of CW-complexes and their application to the classical definition of the torsion of a finitely 
presented group. We define the torsion $\tau_G(\rho)$ of a finitely presented group $G$ endowed with a linear representation $\rho$, see Definition \ref{def:torsiongroup}. This coincides with Wada's twisted Alexander polynomial of $G$, see Theorem~\ref{thm:wada}, due to Wada \cite{wada1994twisted}.

Section~\ref{sec:repre_var} is devoted to the particular case of torsion of a finitely presented group with respect to reducible non-decomposable representations. We give a complete description of the algebraic variety $\mathcal{X}(G)$ of such $\mathrm{SL}_2(\mathbb{C})$ representations (up to conjugation), generalizing previous results by Burde~\cite{Burde:Darstellungen}, de Rham~\cite{DeRham:Introduction}, Heusener-Porti-Suarez-Peiro~\cite{heusener2001deformations, heusener2005deformations}, and later Benard--Conway~\cite{benard2020multivariable}
each component $\mathcal{X}_\varphi(G)$ is associated with a multiplicative character $\varphi$ (satisfying $\varphi^2 \neq 1$), and is isomorphic to the projective space $\mathbb{P} H^1(G,\mathbb{C}_{\varphi^2})$, where $\mathbb{C}_{\varphi^2}$ denotes the coefficients twisted by~$\varphi^2$. 
%See Theorem~\ref{thm:conway}.

\begin{thm}\label{thm:conway}
 
 % A representation $\rho$ in $R(G)$ is reducible if and only if there exists an admissible character $\varphi$, such that $\varphi^2\in V_1(G)$ and $u \in Z^1(G, \C_{\varphi^2} )$ such that $\rho=\rho_{\varphi,u}$. Moreover,
  
  Let $\varphi$ in $\mathbb{T}_G$ be an admissible character with $\varphi^2 \in V_1(G)$. The map
    \begin{align*}
     \mathbb{P}(H^1(G, \C_{\varphi^2})) & \longrightarrow \mathcal{X}_\varphi(G) \\
      [u] & \longmapsto \rho_{\varphi,u}
      \end{align*}
  is an isomorphism. In particular, $\dim \mathcal{X}_\varphi(G)=\depth(\varphi^2)-1$.
\end{thm}
This shows in particular that the dimension of each reducible component is determined by the depth (see Definition~\ref{def:depth}) of the corresponding character $\varphi^2$, itself read off from the characteristic varieties of the group.

Given a reducible $\mathrm{SL}_2(\mathbb{C})$ representation $\rho$, one can denote by $\rho_V$ and $\rho_V^{-1}$ its one-dimensional constituents. Note that if $\rho$ is decomposable, the torsion $\tau_G(\rho)$ is trivially the product $\tau_G(\rho_V)\,\tau_G(\rho_V^{-1})$.
We show in Theorem~\ref{prop:divisibility_curves_torsion} that for a general finitely presented group, this need no longer be an equality: for any reducible representation $\rho$ in $X(G)$, the torsion $\tau_G(\rho)$ only divides the product $\tau_G(\rho_V)\,\tau_G(\rho_V^{-1})$. This motivates the definition of the \emph{defect of the torsion}, see Definition \ref{def:defect}, which measures the failure of equality:
$$
d_{G}(\rho) =
\frac{\tau_{G}(\rho_V)\,
      \tau_{G}(\rho_V^{-1})}
     {\tau_{G}(\rho)}.
$$
We also observe that the known product formula for link groups is in fact a special case of a more general phenomenon: whenever the deficiency of $G$ is $1$, the defect is trivial, i.e. $d_G(\rho) = 1$.

Finally, we show that the defect $d_{G}(\rho)$ is in fact a Laurent polynomial, see Theorem~\ref{prop:defect-form} and give an explicit algorithm to compute it in terms of the entries of the (twisted) Alexander matrix. As a consequence, we show the main result of this paper.

\begin{thm}\label{thm:constant-intro}
\mbox{}
Let $\varphi$ be an admissible character with $\varphi^2\in V_1(G)$.
Consider the variety $\mathcal{X}_\varphi(G)$ of reducible non-abelian 
representations associated with $\varphi$, up to conjugation. Then there exists a finite stratification 
$\mathcal{F}=\{\mathcal{F}_i\}_{i\in\mathbb{Z}}$ such that
$$
\mathcal{X}_\varphi(G)\cong \PP(H^1(G,\C_{\varphi^2}))=
\mathcal{F}_{-1}\supseteq \mathcal{F}_0\supseteq\mathcal{F}_1\supseteq\dots\supseteq\mathcal{F}_n=\emptyset
$$
where each stratum $\mathcal{F}_i$ is a projective subvariety of $\mathcal{X}_\varphi(G)$ and such that the function 
$d_{G}:\mathcal{X}_\varphi(G)\to \C[t^{\pm1}]$ is locally constant and lower semi-continuous with respect to~$\mathcal{F}$.
\end{thm}

\begin{comment}
$d_G(\rho)$ is \emph{locally constant} and \emph{lower semi-continuous} with respect to a finite stratification, by Zariski closed subsets, of the variety of reducible representations $X(G)$.
This provides a geometric understanding of how twisted Alexander polynomials organize themselves within reducible representation families and explains why jumps in the torsion occur only along proper algebraic subsets.
\end{comment}

Finally, in Section~\ref{sec:ex} we compute the twisted-Alexander stratification for some finitely presented groups exhibiting how
the \emph{admissibility} condition in Theorem~\ref{thm:conway} is needed and also displaying non-trivial and non-linear stratifications.

\section{Twisted homology}
\label{sec:TwistedHomology}

Let $\C[t^{\pm 1}]$ be the Laurent polynomial ring, and $\C(t)$ be the field of fractions.

 \subsection{Torsion of a chain complex}           
Let  $C_*$ be a finite chain complex :
$$
C_*=0 \rightarrow C_n \stackrel{\partial_{n-1}} \longrightarrow \cdots \stackrel{\partial_{0}} \longrightarrow C_0 \rightarrow 0,
$$
where $C_i$ are finite dimensional $\C(t)$-vector spaces and $\partial_i$ is linear with $\partial_{i-1} \circ \partial_i=0$  for all $i=0,\dots,n-1$.
The complex $C_*$ is \emph{acyclic} if $H_i(C_*)=0$, for all $i$. % and $H_0(C)=\textrm{Coker} \partial_0$ and $H_n(C)=\textrm{Ker}\partial_{n-1} $.

Let $c_i$ be a given basis of $C_i$ and $h_i$ a sequence of vectors in $\ker (\partial_{i-1}: C_i \rightarrow C_{i-1})$ whose projections form a basis in $H_i(C)$.
 Let $b_i$ be a basis of the image of $\partial_i$, and $\tilde{b}_i$ be a lift of $b_i$ in $C_{i+1}$. The concatenation $b_i h_i \tilde{b}_{i-1}$ forms a basis of $C_i$. Denote by $[u \mid v]$ the determinant of the transition matrix from the basis $u$ to the basis $v$.

\begin{defn}
 The torsion of $(C_*;c,h)$ is
$$
\tau (C_*;c,h)=\prod_{i=0}^n\left[b_i h_i \tilde{b}_{i-1} \mid c_i\right]^{(-1)^{i+1}} \in \C(t)^* / \{\pm 1 \}.
$$
\end{defn}

The torsion does not depend on the choice of $b$ and its lifts, but
depends on the choice of $c$ and $h$.
%as follows:
%$$
%\tau\left(C_* ; c^{\prime}, h^{\prime}\right)=\tau\left(C_* ; c, h\right) \prod_i\left(\frac{\left[h_i^{\prime} %\mid h_i\right]}{\left[c_i^{\prime} \mid c_i\right]}\right)^{(-1)^{i+1}}
%$$

The following lemma will be useful for computations.
\begin{lemma} \cite[Theorem 3.2]{milnor1966whitehead} \label{lem:multi}
Let
$ 0 \rightarrow C^{\prime} \rightarrow C \rightarrow C^{\prime \prime} \rightarrow 0
$ be an exact sequence of chain complexes of length $m$. Assume that the vector spaces $C'_i,C_i,C_i''$ and $H_i(C'),H_i(C),H_i(C'')$ have distinguished bases. Then
$$
\tau(C)=\tau\left(C^{\prime}\right) \tau\left(C^{\prime \prime}\right) \tau(\mathcal{H}) \prod_{i=0}^m [c_i' c_i'' \mid c_i]^{(-1)^{i+1}},
$$
where $\mathcal{H}$ is the related long exact sequence in homology viewed as a based acyclic complex.
\end{lemma}

Let $M$ be a finitely generated $\C[t^{\pm 1}]$-module. Since $\C[t^{\pm 1}]$ is a principal ideal domain, the module $M$ can be decomposed as a direct sum of cyclic modules. The \emph{order} $\Delta(M)$ of $M$ is the product of the generators of the torsion part. It is defined up to multiplication by $ut^n$ for $u \in \C^*$ and $n \in \mathbb{Z}$.

\subsection{Twisted Alexander polynomials}
Let $X$ be a finite CW-complex and $p: \tilde{X} \rightarrow X$ be the universal covering. It inherits a structure of CW-complex from $X$. The cells of $\tilde{X}$ are oriented such that the restriction of $p$ is orientation preserving. Let $x \in X$ be some basepoint and denote $G=\pi_1(X;x)$. The action of $G$ by deck transformations on $\tilde{X}$ induces a structure of $\mathbb{C}[G]$-module on the complex $C_*(\tilde{X})$.
Note that each $C_k(\tilde{X};\C)$ is freely generated by (pre-images of) $k$-cells of $X$ and has finite rank. 
Let us now fix an epimorphism $$\varepsilon: G \longrightarrow \mathbb{Z}.$$
The group homomorphism extends naturally to an epimorphism of algebras $\varepsilon: \mathbb{C}[G] \rightarrow \mathbb{C}[t^{\pm 1}].$
Consider now a representation
$$
\rho: G \longrightarrow \SL_2(\C).
$$
 The tensor product $\varepsilon \otimes \rho$ induces a structure of $\C[G]$-module on $\mathbb{C}[t^{ \pm 1}] \otimes_{\mathbb{C}} \C^2$, as follows:
$$
(p \otimes v) \cdot x=(p \varepsilon(x)) \otimes(\rho(x) v), \quad x \in G.
$$

\begin{defn}\label{defn:twisted-complex}
The chain complex of $(X, \rho)$ is the complex of $\mathbb{C}[t^{\pm 1}]$-modules:
$$
C_*^{\rho}(X,\C[t^{\pm1}])=(\C[t^{\pm1}]\otimes \C^2)\otimes_{\C[G]} C_*(\tilde{X} ; \C).
$$   
The homology $H_*^{\rho}(X ; \mathbb{C}[t^{ \pm 1}])$ is the homology of $C_*^{\rho}(X,\C[t^{\pm1}])$. 
\end{defn}
Note that the chain complex and homology of $(X,\rho)$ depend on $\varepsilon$, which we omit from the notation for brevity.
 We denote
$$C_*^{\rho}(X, \mathbb{C}(t))=C_*^{\rho}(X,\mathbb{C}[t^{\pm1}]) \otimes_{\mathbb{C}[t^{\pm1}]} \mathbb{C}(t).$$
Since $\C(t)$ is flat over $\C\left[t^{ \pm 1}\right]$, one has
$$
H_*^{\rho}(X ; \C(t)) \simeq H_*^{\rho}\left(X ; \C\left[t^{ \pm 1}\right]\right) \otimes \C(t).
$$

The complex $C_*^{\rho}(X,\mathbb{C}(t))$ is based by elements of the form $1\otimes e_i \otimes \tilde{c}_k$, where $\left\{e_i\right\}$ is a basis of $\C^2$ and $\left\{\tilde{c}_k\right\}$ is a basis of the $\C[G]$-module  $C_*(\tilde{X};\C)$. 

\begin{defn} \label{tors}
Fix a collection of bases of the homology  $H_*^{\rho}(X ; \C(t))$. The torsion of $(X,\rho,\varepsilon)$ with respect to this collection is
$$
\tau_{X}(\rho)=\tau\left(C_*^{\rho}(X, \C(t))\right) \in \C(t)^*/ \{ut^n\},
$$
for $u \in \C^*$ and $n \in \Z$.
\end{defn}

\begin{defn}\label{defn:TAP}
  For any non-negative integer $k \in \mathbb{N}$, the \emph{Alexander polynomial} $\Delta_X^k(\rho)$ of $(X,\rho)$ is the order of the $\mathbb{C}[t^{\pm 1}]$-module $H_k^{\rho}(X;\C[t^{\pm 1}])$.
 \end{defn}
 
\begin{thm}[\cite{kirklivingston1999twisted}~Theorem 3.4]\label{thm:k-l}
Let $X$ a CW-complex and $\rho:\pi_1(X)\to \SL_2(\C)$ be a representation. Then,
$$
\displaystyle\tau_X(\rho)=\frac{\prod_i \Delta^{2i+1}_X(\rho)}{\prod_i\Delta^{2i}_X(\rho)}.
$$
\end{thm}

\section{Torsion of a group}\label{sec:twistedcc}

\subsection{Torsion of presentation complexes}
In this section, we extend the topological definitions of twisted invariants to the group setting. We use the standard construction of a 2-dimensional CW-complex from a group presentation. Let $G$ be a finitely presented group.

\begin{defn} \label{def:prescomplex}
Let $\mathcal{P} = \langle x_1,\dots, x_n : r_1, \dots, r_m \rangle$ be a finite presentation of the group $G$. 
The \emph{presentation complex} $X_{\mathcal{P}}$ is a $2$-dimensional CW-complex constructed as follows:
\begin{enumerate}
    \item $X_{\mathcal{P}}$ has a single $0$-cell $e^0$.
    \item The $1$-skeleton $X_{\mathcal{P}}^{(1)}$ is a wedge of $n$ circles, with each circle corresponding to a generator $x_i$.
    \item For each relation $r_j$, a $2$-cell $e^2_j$ is attached along the loop in $X_{\mathcal{P}}^{(1)}$ specified by the word $r_j$.
\end{enumerate}
By construction, the fundamental group of the complex satisfies $\pi_1(X_{\mathcal{P}}) \cong G$.
\end{defn}

\begin{thm}[\cite{wada1994twisted, kirklivingston1999twisted}]\label{thm:presentation-independence}
Let $\varepsilon: G \rightarrow \Z$ be  an epimorphism and $\rho: G \rightarrow \SL_2(\C)$ be a representation. 
Let $\mathcal{P}$ be a finite presentation of $G$. 
The torsion of the complex $C_*^{\rho}(X_{\mathcal{P}}; \C(t))$ depends only on the triplet $(G,\rho,\varepsilon)$, 
up to multiplication by $ut^k$ (for $u \in \mathbb{C}^*$ and $k \in \mathbb{Z}$), but not on the choice of~$\mathcal{P}$.
\end{thm}

Theorem \ref{thm:presentation-independence} was proved by Wada \cite{wada1994twisted} for a certain quotient of twisted Alexander polynomials. 
Note that the result holds for a representation $\rho$ in any linear group $\GL_d(\C)$ but we focus in this paper on $\SL_2(\C)$-representations. The interpretation of this quotient as a Reidemeister torsion was shown by Kirk and Livingston, see \cite{kirklivingston1999twisted}. 
This result  justifies the following definition.

\begin{defn}[Torsion of a Group] \label{def:torsiongroup}
Let $G$ be a finitely presented group, and $\varepsilon: G \to \mathbb{Z}$ be an epimorphism. For any representation
$\rho: G \to \mathrm{GL}_d(\C)$, the \emph{torsion} of $(G,\rho)$ and $\varepsilon$ is defined as the torsion of its presentation complex:
$$
\tau_{G}(\rho) := \tau\left(C_*^{\rho}(X_{\mathcal{P}}; \C(t))\right) \in \C(t)^* / \{u t^k\}.
$$
\end{defn}

The torsion of $(G,\rho)$ depends obviously on the fixed homomorphism $\varepsilon$, omitted from the notation. 

\begin{rem}
By Theorem \ref{thm:k-l}, the torsion $\tau_G(\rho)$ coincides with 
$\Delta^1_{X_{\mathcal{P}}}(\rho)/\Delta^0_{X_{\mathcal{P}}}(\rho)$. Indeed,
 $X_{\mathcal{P}}$ is a two-dimensional complex. In particular $H_2^{\rho}(X_{\mathcal{P}}; \C[t^{\pm1}])$ is free and $\Delta^2_{X_{\mathcal{P}}}(\rho) = 1.$
\end{rem}
%Wada proved in \cite{wada1994twisted} that $\tau_G(\rho)$ does not depend the choice of the presentation $\mathcal{P}$. 
%Note t Kirk and Livingston showed the exact relation between the Reidemester torsion and the twisted Alexander polynomial, which is summarized by the following theorem.

\begin{proof}
By Tietze's Theorem, two finite presentations % $\mathcal{P} = \langle X \mid R \rangle$ and $\mathcal{P}' = \langle X' \mid R' \rangle$ 
of the group $G$ are related by a finite sequence of two types of transformations (and their reverses). We show that $\tau(C_*^{\rho}(X_{\mathcal{P}}; \C(t)))$ is invariant by these two transformations.

The first type of transformation is given by adding a generator and a defining relation. Let $\mathcal{P} = \langle X : R \rangle$ be a presentation of $G$, and $\mathcal{P}' = \langle X \cup \{y\} : R \cup \{yw^{-1}\} \rangle$ 
be obtained from $\mathcal{P}$ by this transformation. Here $y$ is a new generator and $w$ is a word in $X$.
The presentation complex $X_{\mathcal{P}'}$ is obtained from $X_{\mathcal{P}}$ by attaching a $1$-cell (corresponding to $y$) and a 
$2$-cell (corresponding to $yw^{-1}$). This pair of cells constitutes an elementary expansion of the CW-complex and $X_{\mathcal{P}'}$ 
is simple homotopy equivalent to $X_{\mathcal{P}}$. It follows that $\tau_{X_{\mathcal{P}'}}(\rho) = \tau_{X_{\mathcal{P}}}(\rho)$.

The second type of transformation is given by adding a redundant relation.
Let $\mathcal{P}' = \langle X : R \cup \{r\} \rangle$, where $r$ is a combination of relations of $R$. %Let $d = \dim \rho$. 
The presentation complex $X_{\mathcal{P}'}$ is obtained from $X_{\mathcal{P}}$ by attaching a $2$-cell $e^2_r$  along a loop in the $1$-skeleton $X_{\mathcal{P}}^{(1)}$,  null-homotopic in $X_{\mathcal{P}}$. 
Then $C_2^{\rho}(X_{\mathcal{P}'}; \C(t))$ is obtained from $C_2^{\rho}(X_{\mathcal{P}}; \C(t))$ by adding a free summand, without changing the image of the boundary map $\partial_1$. We obtain an isomorphism of  $\mathbb{C}(t)$-vector spaces
$$
C_*^{\rho}(X_{\mathcal{P}'}; \C(t)) \cong C_*^{\rho}(X_{\mathcal{P}}; \C(t)) \oplus D_*
$$
where $D_*$ is a chain complex concentrated entirely in degree $2$. Clearly, $\tau(D_*) = 1 \in \C(t)^*/\{ut^k\}$
 and by multiplicativity of the torsion, 
$\tau(C_*^{\rho}(X_{\mathcal{P}'})) = \tau(C_*^{\rho}(X_{\mathcal{P}})) \cdot \tau(D_*) = \tau_{X_{\mathcal{P}}}(\rho)
$.
\end{proof}
%By the next proposition, the torsion of a group is determined by the Alexander polynomials of any presentation complex.

%\begin{prop} \label{prop:kl} \cite[Theorem 3.4]{kirklivingston1999twisted}
%Let $\mathcal{P}$ be a finite presentation of $G$. For any representation
%$\rho: G \to \SL_2(\C)$ such that $H_1^{\rho}(X_{\mathcal{P}}; \C[t^{\pm1}])$ is a torsion $\C[t^{\pm1}]$-module, the following holds:
%$$
%\tau_{G}(\rho) = \frac{\Delta^1_{X_{\mathcal{P}}}(\rho)}{ \Delta^0_{X_{\mathcal{P}}}(\rho)} \in \C(t)^* / \{u t^k\}.
%$$
%\end{prop}

%Proposition \ref{prop:kl} follows directly from Theorem \ref{thm:k-l} and the fact that $X_{\mathcal{P}}$ is a two-dimensional complex. In particular $H_2^{\rho}(X_{\mathcal{P}}; \C[t^{\pm1}])$ and $\Delta^2_{X_{\mathcal{P}}}(\rho) = 1.$

\subsection{The Alexander matrix} \label{section:alexmatrix}

Let $F_n=\left\langle x_1,\dots,x_n\right\rangle$ be the free group with $n$ generators.
Let $G$ be a group and $\mathcal{P} = \langle x_1, \dots, x_n : r_1, \dots, r_m \rangle$ be a finite presentation of $G$.
 Fix an epimorphism $\varepsilon: G \rightarrow \Z$. Let $\rho: G \rightarrow G L_2(\C)$ be a representation. Denote by $\mathcal{M}_2(\C[t^{\pm 1}])$ the algebra of $2 \times 2$ matrices over $\C[t^{\pm 1}]$.
Then $\varepsilon \otimes \rho$ defines a ring homomorphism 
\[
\begin{array}{rcl}
\mathbb{Z}[G] & \longrightarrow & \mathcal{M}_2(\mathbb{C}[t^{\pm 1}]) \\
\gamma & \longmapsto & t^{\varepsilon(\gamma)} \rho(\gamma).
\end{array}
\]
Set
\[
\Phi : \mathbb{Z}[F_n] \longrightarrow \mathbb{Z}[G]
\xrightarrow{\varepsilon \otimes \rho} \mathcal{M}_2(\mathbb{F}[t^{\pm 1}]).
\]

\begin{defn}
The \emph{Alexander matrix} of $(G, \varepsilon, \rho)$ is the $2m\times 2n$ block matrix whose $(i,j)$ block $(2\times2)$ equals $\Phi\!\left(\dfrac{\partial r_i}{\partial x_j}\right)$.
For brevity, we use the notation $A_G(\rho)$, with the dependence on $\varepsilon$ understood.
\end{defn} 

Let  $X_\mathcal{P}$ be the complex associated to the presentation
$\mathcal{P}$, with universal cover $\widetilde{X}_\mathcal{P}$.  The cellular
$\Z[G]$-complex with bases given by fixed lifts of cells is

\[ 0 \rightarrow
C_2(\widetilde X_\mathcal P)\xrightarrow{\ \partial_2\ } C_1(\widetilde X_\mathcal P)\xrightarrow{\ \partial_1\ } C_0(\widetilde X_\mathcal P) \rightarrow 0.
\]
The boundary map is given by Fox derivatives as follows:
\[
\partial_2(\widetilde{r_i}) = \sum_{j=1}^n \frac{\partial r_i}{\partial x_j}\cdot \widetilde{x_j},
\qquad
\partial_1(\widetilde{x_j}) = (x_j-1)\cdot \widetilde{e_0}.
\]
Equip $\C[t^{\pm1}]^2$ with the structure of a $\Z[G]$-module  via
$\Phi$, i.e.\ $v\cdot g = v\cdot \Phi(g)$. By definition,
\[
C_*^{\rho}(X_{\mathcal{P}}; \C[t^{\pm 1}] )= \C[t^{\pm1}]^2 \otimes_{\Z[G]} C_*(\widetilde X_\mathcal P).
\]
Since $C_2,C_1,C_0$ are free of ranks $m,n,1$, we get identifications
\[
C_2^{\rho}(X_{\mathcal{P}}; \C[t^{\pm 1}] ) \cong \C[t^{\pm1}]^{2m},\qquad C_1^{\rho}(X_{\mathcal{P}}; \C[t^{\pm 1}] ) \cong \C[t^{\pm1}]^{2n},
\]
compatible with the lifted bases above (each cell contributes a $\C[t^{\pm1}]^2$ block).

\medskip
\begin{prop} \label{prop:boundary}
In these bases, the boundary map $\partial_1$ 
is represented by the Alexander matrix $A_G(\rho)$.
\end{prop}

\begin{proof}
Applying $\otimes_{\Z[G]}\C[t^{\pm1}]^2$ to the Fox calculus formula for $\partial_2$, the image of the $i$-th cell $\widetilde{r_i}$ (hence of the $i$-th coordinate block of $C_2^{\varepsilon\otimes\rho}$) is
\[
\sum_{j=1}^n \Phi\!\left(\frac{\partial r_i}{\partial x_j}\right)\cdot \widetilde{x_j},
\]
which, written in matrix form acting on row vectors, is precisely the $i$-th block row of $A_G(\rho)$ acting on the $j$-th block. \qedhere
\end{proof}

Following \cite[Lemma 1]{wada1994twisted}, there exists some $i$ such that
$\Phi(x_i - 1)$ has a non-zero determinant. Let
$p_i : (\C[t^{\pm 1}]^2)^n \longrightarrow (\C[t^{\pm 1}]^2)^{n-1}$ be the projection in
the direction of the $i$-th copy of $\C[t^{\pm 1}]^2$. Define
\[
Q_i =
\begin{cases}
\gcd\{ (2(n-1) \times 2(n-1))\text{-minors of } (p_i A_G(\rho)) \} & \text{if } m \geq n-1 \\[4pt]
0 & \text{otherwise.}
\end{cases}
\]

\begin{theorem}\cite{wada1994twisted} \label{thm:wada}
 If
$H_1^{\rho}(X_{\mathcal{P}}; \mathbb{C}[t^{\pm 1}])$ is torsion, then
\[
\tau_G(\rho) = \frac{Q_i}{\det(\Phi(x_i - 1))}.
\]
\end{theorem}

\section{Representation varieties}\label{sec:repre_var}
			
Let $G$ be a 
finitely presented group. Denote by $R(G)$ the set of representations of $G$ into $\SL_2(\mathbb{C})$:
$$
R(G)=\text{Hom}(G, \SL_2(\mathbb{C})).
$$
Following Proposition \ref{var}, $R(G)$ is known as the \emph{representation variety} of $G$.

\begin{prop} \label{var}
The set of $R(G)$ is an affine algebraic set.
\end{prop}

\begin{proof}
Consider a presentation of $ G=\langle x_1,\ldots, x_n : r_1,\ldots, r_m \rangle$. To this presentation, one associates an algebraic embedding of $R(G)$ in $(\C^{4})^n$.
Let $\rho$ be an element of $R(G)$. After fixing a basis, $\rho(x_i)$ can be given by a matrix $A_i \in \SL_2(\C) $, determined by four complex numbers for each $i=1,\ldots, n$. The condition $\det(A_i)= 1$ induces a polynomial equation in the entries of $A_i$.
For all $j=1,\ldots,m$, the relation $ r_j $ induces also
a polynomial equation in the entries of the matrices.
\end{proof}     
\subsection{Generalities on $\SL_2(\C)$-representations} \label{section:generalisties}

\begin{defn}
A representation $\rho \in R(G)$ is called \emph{abelian} if the image $\rho(G)$ is an abelian group. 
Analogously, $\rho \in R(G)$ is called \emph{reducible} if it admits a non-trivial invariant subspace. Finally, $\rho \in R(G)$ is called \emph{decomposable} if it can be written as $\rho=\rho_1\oplus \rho_2 $, or equivalently it is conjugate to one such that 
$\rho(x)=\begin{pmatrix}
*& 0 \\
0 & *
\end{pmatrix}$
for any $x\in G$.
\end{defn}

\begin{remark}
Let $\rho$ be a reducible representation. One can choose a basis $(e_1,e_2)$ of $\mathbb{C}^2$, such that $e_1$ generates the first
invariant subspace. This implies that, up to a conjugation of $\rho$, for all $x \in G$, the matrix $\rho(x)$ is upper triangular:
$$\rho(x)=\begin{pmatrix}
                        *& * \\
                         0 & *
\end{pmatrix}.$$
\end{remark}

 Let $G^{\prime}=[G,G]$ be the commutator subgroup of~$G$ and $G''=(G')'$. The following shows that reducible representations depend only on $G/G''$, the largest metabelian quotient of~$G$.
\begin{prop}\cite[Lemma~1.2.1]{culler1983varieties} \label{prop:trace2}
    A representation $\rho \in R(G)$  is reducible if and only if $\tr([\rho(a), \rho(b)])=2$ for all $a,b\in G.$
\end{prop}

\begin{prop}
 Any reducible $\SL_2(\C)$-representation of $G$ factors through a representation of $G/G^{\prime\prime}.$ 
\end{prop}

\begin{proof}
 Let $\rho$ be a reducible representation. For all $a,b\in G$, the images of $a$ and $b$ have the form $\rho(a)=\begin{pmatrix}
                        \lambda_1& * \\
                         0 & \lambda_1^{-1}
\end{pmatrix}$ and
$\rho(b)=\begin{pmatrix}
                        \lambda_2& * \\
                         0 & \lambda_2^{-1}
\end{pmatrix}$.
This implies that $[\rho(a),\rho(b)]=\begin{pmatrix}
                        1& * \\
                         0 & 1
\end{pmatrix}$, and the image of any commutator has this form. Let now $c_1,c_2$ be two elements of $G'$. Writing $\rho(c_1)=\begin{pmatrix}
                        1& z_1 \\
                         0 & 1
\end{pmatrix}$,
$\rho(c_2)=\begin{pmatrix}
                        1& z_2 \\
                         0 & 1
\end{pmatrix}$, we get
 $[\rho(c_1), \rho(c_2)]=\begin{pmatrix}
                        1& z_1+z_2-z_1-z_2 \\
                         0 & 1
\end{pmatrix}=\Id$. This shows that $\rho$ is trivial on~$G^{\prime\prime}$.
\end{proof}

\subsection{A parametrization of reducible representations}\label{subs:red}

The goal of this section is to study the space of reducible representations up to conjugation, related to a fixed character $\varphi: G\to \C^*$.
Let $G$ be a finitely presented group and $H=G/[G,G]$ be its abelianization. Suppose that $H$ is torsion-free with basis $t_1,\dots,t_n$. Any multiplicative character $\varphi: G \rightarrow \C^\times$ factors through $H$ and it is determined by the vector $(\varphi_1,\dots,\varphi_n)$ where $\varphi_i=\varphi(t_i) \in \C^\times$. This identifies the group of such characters with the complex torus:
 $$\mathbb{T}_G=  \text{Hom}(G,\C^\times) \simeq (\C^\times)^n.$$ 
Given a character $\varphi \in \mathbb{T}_G$, denote the homology with coefficients twisted by $\varphi$ by $ C_*(X_{\mathcal{P}}; \C_\varphi) = \C \otimes_{\Z G} C_*(\tilde{X_{\mathcal{P}}}).$
 
\begin{defn} \label{def:depth}
The \emph{depth} of $\varphi$ is the integer $\depth(\varphi)=\operatorname{dim}_{\C} H^{1}\left(G, \C_{\varphi}\right)$.
The $d$-th characteristic variety $V_d(G)$ of $G$ with coefficients in $\C$ is, for $d \geq 0$
$$
V_d(G)=\left\{\varphi \in (\C^*)^n \mid \depth(\varphi) \geqslant d \}.\right.
$$
\end{defn}
Note that $r=\depth(\varphi)$ if and only if $ \varphi \in V_r\setminus V_{r+1}.$
The characteristic varieties are algebraic varieties in $(\C^\times)^n$,  which are nested ($V_{d+1} \subset V_d$) and depend only on $G$. By Hironaka \cite{hironaka1997alexander} they can be expressed as the zero loci of the Fitting ideals of the Alexander module; in practice, these ideals are computed from an Alexander matrix, see Section \ref{section:alexmatrix}.

Let $T$ be the torsion subgroup of $G/G'$.
\begin{defn}
A character $\varphi$ in $\mathbb{T}_G$ is \emph{admissible} if $\varphi^2$ is not trivial and $\varphi(T)=1$.
\end{defn}

Up to conjugation, we may assume that any reducible representation 
$\rho : G \rightarrow \SL_2(\C)$ has the following form 
$$\rho(x)=\begin{pmatrix}
\varphi(x)& * \\
0 & \varphi(x)^{-1}
\end{pmatrix}$$ 
for all $x \in G$ and a given character $\varphi \in \mathbb{T}_G$. 

Let us now assume that $\varphi \in \mathbb{T}_G$ is admissible 
and let $u:G \rightarrow \C$ be a map.
Define $\rho_{\varphi,u}:G \rightarrow \SL_2(\C)$ for all $x \in G$ by  
$$\rho_{\varphi,u}(x)=\begin{pmatrix}
\varphi(x)&  \varphi(x)^{-1}u(x)\\
0 & \varphi(x)^{-1}
\end{pmatrix}.$$ 

\begin{prop} \label{prop:cocycles}
The following hold:
\begin{enumerate}[label=(\roman*)]
    \item the map $\rho_{\varphi,u}$ is a (reducible) representation if and only if
    $u \in Z^1(G,\C_{\varphi^2})$;
    \item if $[u]=\lambda [u']$ in $H^1(G,\C_{\varphi^2})$, for some $\lambda \in \mathbb{C}^*$ then
    $\rho_{\varphi,u}$ and $\rho_{\varphi,u'}$ are conjugate;
    \item $\rho_{\varphi,u}$ is abelian if and only if the class of $u$ in
    $H^1(G,\C_{\varphi^2})$ is trivial.
\end{enumerate}
\end{prop}

\begin{proof} 
 The map $\rho_{\varphi,u} $ is a representation if and only if for all $x,y \in G$ the equality $\rho_{\varphi,u}(xy)=\rho_{\varphi,u}(x)\rho_{\varphi,u}(y) $ holds.
This is equivalent to $\varphi(xy)^{-1}u(xy)=\varphi(xy^{-1})u(y)+\varphi(xy)^{-1}u(x) $. Multiplying both sides by $\varphi(xy)$ we get $u(xy)=u(x)+\varphi(x^2)u(y)=u(x)+\varphi^2(x)u(y)$, and $u$ is a cocycle in $Z^1(G,\C_{\varphi^2})$. 

%Now the class of $u$ is zero if $u$ a coboundary, ie if there exists $z\in \C $ such that $u(x)=(\varphi(x)-1)z$, for all  $x\in G$.

Consider now $u$ and $u'$ with $[u]=\lambda [u^{\prime}]$ in 
$H^1(G, \C_{\varphi^2})$, ie $u'-\lambda u$ is a coboundary. Thus $u^{\prime}(a)=\lambda u(a)+c(a)$ for all $a \in G$, where $c$ is a coboundary: there exists $z\in \C$ such that $c(a)= z(\varphi^2(a)-1)$ for all $a \in G$.
%Recall that 
%$\rho_{\varphi,u}(a)=\begin{pmatrix}
 %                       \varphi(a)&  \varphi(a)^{-1}u(a)\\
  %                       0 & \varphi(a)^{-1}
   %               \end{pmatrix}$,
%$\rho_{\varphi,u^{\prime}}(a)=\begin{pmatrix}
 %                       \varphi(a)&  \varphi(a)^{-1}u^{\prime}(a)\\
  %                       0 & \varphi(a)^{-1}
   %               \end{pmatrix}$.
Define the matrix $M=\begin{pmatrix}
                        \lambda_1^{-1}&  z\lambda_1^{-1}\\
                         0 & \lambda_1
                  \end{pmatrix}$,
where $\lambda_1^2=\lambda$. Then the matrix $M^{-1}\rho_{\varphi,u}(a)M$ can be computed as $$\begin{pmatrix}
                        \varphi(a)&  z\varphi(a)+\lambda_1^{2}\varphi(a)^{-1}u(a)-z\varphi(a)^{-1}\\
                         0 & \varphi(a)^{-1}
                  \end{pmatrix}=$$ $$\begin{pmatrix}
                        \varphi(a)&  \varphi(a)^{-1}(\lambda u(a)+ z(\varphi(a)^2-1))\\
                         0 & \varphi(a)^{-1}
                  \end{pmatrix}=\begin{pmatrix}
                        \varphi(a)&  \varphi(a)^{-1} u^{\prime}(a)\\
                         0 & \varphi(a)^{-1}
                          \end{pmatrix},$$
 which coincides with $\rho_{\varphi,u^{\prime}}(a)$ and $\rho_{\varphi,u}$ and $\rho_{\varphi,u^{\prime}}$ are conjugated.

Now $\rho_{\varphi,u}$ is abelian if and only if there exists $A\in \SL_2(\C)$ such that 

\begin{equation} \label{equa} DA=A\rho_{\varphi,u}(x),
\end{equation} where $D$ is a diagonal matrix with entries 
$\varphi(x)$ and $\varphi(x)^{-1}$.
Denote $A=\begin{pmatrix}
 a&b \\
c& d
\end{pmatrix}$.
Equation \eqref{equa} gives the following conditions: 
\begin{align*}
    b\varphi(x) &= \, a\varphi(x)^{-1}u(x)+b\varphi(x)^{-1}, \\
    c\varphi(x)^{-1} &= \,  c\varphi(x),\\
    d\varphi(x)^{-1}&= \, c\varphi(x)^{-1}u(x)+d\varphi(x)^{-1}.
\end{align*}

Note that if $\varphi(x)=\pm 1$ for all $x$,  then $au(x)=cu(x)=0$. Since $A$ is invertible, one has $a\neq 0$ or $c \neq 0$ and thus $u(x)=0$. In particular $[u]=0$ in $H^1(G,\C_{\varphi^2})$.
 If for some $x_0 \in G$, we have $\varphi(x_0)\neq \pm 1$, then $c=0$
and the first equation implies $au(x)=b(\varphi^2(x)-1)$for all $x\in G$. We obtain $a\neq 0$ and $u(x)=\frac{b}{a}(\varphi^2(x)-1)$. Hence $u$ is a coboundary.
\end{proof}

Let $\varphi$ be an admissible character such that $H^1(G, \C_{\varphi^2} )$ is not trivial. This condition is equivalent to $\varphi^2 \in V_1(G)$, see Definition \ref{def:depth}. 
Consider the 
 set $\mathcal{R}_\varphi(G)$ of reducible, non-abelian representations
$$ \mathcal{R}_\varphi(G)= \left\{ \rho_{\varphi,u} \in R(G), \ [u] \neq0\in H^1(G, \C_{\varphi^2} )\right\} .$$

%\begin{rem}
 %   With this notation we can restate Lemma~\ref{lemma:cocycles} as follows:  A representation $\rho$ in $R(G)$ is reducible if and only if there exists an admissible character $\varphi$, such that $\varphi^2\in V_1(G)$ and $u \in Z^1(G, \C_{\varphi^2} )$ such that $\rho=\rho_{\varphi,u}$.
  %  Moreover, $\rho=\rho_{\varphi,u}$ is a reducible non-abelian representation if and only if $\rho\in \mathcal{R}_\varphi(G)$.
%\end{rem}

\begin{lemma} \label{lemma:algvar}
Denote $\mathcal{X}_{\varphi}(G)=\mathcal{R}_{\varphi}(G)/\sim$ where two representations are equivalent 
if they differ by postcomposition with an inner automorphism of $\SL_2(\C)$.
Then $\mathcal{X}_\varphi(G)$ is an algebraic variety.
\end{lemma}

We postpone the proof of Lemma~\ref{lemma:algvar} to the end of the section.

\begin{comment}
\begin{thm}\label{thm:conway}
 
 % A representation $\rho$ in $R(G)$ is reducible if and only if there exists an admissible character $\varphi$, such that $\varphi^2\in V_1(G)$ and $u \in Z^1(G, \C_{\varphi^2} )$ such that $\rho=\rho_{\varphi,u}$. Moreover,
  
  Let $\varphi$ in $\mathbb{T}_G$ be an admissible character with $\varphi^2 \in V_1(G)$. The map
    \begin{align*}
     \mathbb{P}(H^1(G, \C_{\varphi^2})) & \longrightarrow \mathcal{X}_\varphi(G) \\
      [u] & \longmapsto \rho_{\varphi,u}
      \end{align*}
  is an isomorphism. In particular, $\dim \mathcal{X}_\varphi(G)=\depth(\varphi^2)-1$.
\end{thm}
\end{comment}

\subsection{Proof of Theorem~\ref{thm:conway}}
%\begin{proof}[Proof of Theorem~\ref{thm:conway}]

%The first part of the Theorem is guaranteed for the Lemma~\ref{lemma:cocycles}. 
%Recall that the map $\mathbb{P}(H^1(G,\mathbb{C}_{\varphi^2}))\to \mathcal{X}_\varphi(G)$ is defined as 
%$$
%u\mapsto 
%\rho_{\varphi,u}=
%\left( 
%\array{cc}
%\varphi & \varphi^{-1} u\\
%0 & \varphi^{-1}
%\endarray
%\right)
%$$
%and a section is given by 
%$$
%\rho=
%\left( 
%\array{cc}
%\varphi & z\\
%0 & \varphi^{-1}\\
%\endarray
%\right) 
%\mapsto u = \varphi z.
%$$
\begin{proof}
One needs to prove that this is actually one-to-one, that is 
$u=u^{\prime}$ as elements of $\mathbb{P}(H^1(G, \C_{\varphi^2}))$ if and only if 
$\rho_{\varphi,u}= \rho_{\varphi,u^{\prime}}$ as elements of $\mathcal{X}_\varphi(G)$.

Conversely, let $\rho_{\varphi,u}, \rho_{\varphi,u^{\prime}}\in R_{\varphi}(G) $ such that $M^{-1}\rho_{\varphi,u}(a)M=\rho_{\varphi,u^{\prime}}(a)$. Note that one can choose $M$ such that $M=\begin{pmatrix}
                        x&  y\\
                         0 & 1
                  \end{pmatrix}$, $x\in \C^*,y\in \C$.
One has,
$$\rho_{\varphi,u^{\prime}}(a)=M^{-1}\rho_{\varphi,u}(a)M=\displaystyle\frac{1}{x}\begin{pmatrix}
                        x\varphi(a)&   y\varphi(a)+ \varphi(a)^{-1}u(a)-y\varphi(a)^{-1}\\
                        0 & x\varphi(a)^{-1}
                  \end{pmatrix}=$$
                  
                  $$\frac{1}{x}\begin{pmatrix}
                        x\varphi(a)&  \varphi(a)^{-1} (u(a)+ y(\varphi(a)^2-1))\\
                         0 & x\varphi(a)^{-1}
                  \end{pmatrix}.$$
                  Hence $x\displaystyle u^{\prime}(a)=u(a)+ y(\varphi(a)^2-1)$, that is,  $x\displaystyle u'-u=y(\varphi(a)^2-1)$ is a coboundary, and thus $u=u^{\prime}$ in $ \PP( H^1(G, \C_{\varphi^2} ))$.
\end{proof}

\subsection{Proof of Lemma \ref{lemma:algvar}}
%\begin{proof}[Proof of Lemma \ref{lemma:algvar}]
\begin{proof}
By Proposition~\ref{prop:trace2}, a representation $\rho:G\to\SL_2(\C)$ is
reducible iff for every pair $\mu,\mu'\in G$, we have
$\operatorname{tr}([\rho(\mu),\rho(\mu')])=2$. These are polynomial relations
in the entries of $\rho(\mu_i)$, where the $\mu_i$ are the generators of $G$.
By Hilbert's basis theorem, the ideal they generate is finitely generated.
Together with $\det\rho(\mu_i)=1$ and the relations of $G$, this shows that
$R(G)$ is an algebraic variety. Adding the equations
$\operatorname{tr}\rho(\mu_i)=\lambda_i+\lambda_i^{-1}$ gives $R_\varphi(G)$.

Let $M_i=\begin{pmatrix}\lambda & z_i\\ 0 & \lambda^{-1}\end{pmatrix}$,
$i=1,2$, and $P=\begin{pmatrix}a&b\\c&d\end{pmatrix}\in\GL_2(\C)$.
Assume $PM_1P^{-1}=M_2$, i.e.
\begin{equation}\label{eq:z1z2}
\frac{1}{ad-bc}
\begin{pmatrix}
  ad\lambda-acz_1-\frac{bc}{\lambda} & -ab\lambda+a^2z_1+\frac{ab}{\lambda}\\[2pt]
  cd\lambda-c^2z_1-\frac{cd}{\lambda} & -bc\lambda+acz_1+\frac{ad}{\lambda}
\end{pmatrix}=M_2 .
\end{equation}
The upper-left and lower-left entries give
\[
c\bigl(az_1-b(\lambda-\lambda^{-1})\bigr)=0,
\qquad
c\bigl(cz_1-d(\lambda-\lambda^{-1})\bigr)=0 .
\]
Hence either $c=0$ or both brackets vanish.

\emph{Case $c\neq 0$.}
If $\lambda=\pm1$, the second equation gives $z_1=0$, and then $z_2=0$, so
$M_1=M_2=\pm\mathrm{Id}$.
If $\lambda\neq\pm1$, then
$b=\frac{az_1}{\lambda-\lambda^{-1}}$ and $d=\frac{cz_1}{\lambda-\lambda^{-1}}$,
so $\det\begin{pmatrix}a&b\\c&d\end{pmatrix}=0$, a contradiction.
Thus, as soon as $M_1\neq\pm\mathrm{Id}$, necessarily $c=0$.

\emph{Case $c=0$.} Then $ad\neq0$ and the upper-right entry of
\eqref{eq:z1z2} gives $z_2=\frac{az_1-b(\lambda-\lambda^{-1})}{d}$, i.e.
\[
az_1-dz_2=b(\lambda-\lambda^{-1}).
\]

Let $n$ be the number of generators of a finite presentation of $G$, and let
$\rho_1,\rho_2:G\to\SL_2(\C)$ be non-abelian with
$\rho_i(\mu_j)=\begin{pmatrix}\lambda_j & z_{i,j}\\ 0&\lambda_j^{-1}\end{pmatrix}$.
They are equivalent iff there exists $P\in\GL_2(\C)$ with
$P\rho_1(\mu_j)P^{-1}=\rho_2(\mu_j)$ for all $j$.
Since $\rho_1$ is non-abelian, $\rho_1(\mu_j)\neq\pm\mathrm{Id}$ for some $j$, so
by the above we have $c=0$ and
\[
(z_{1,j},\, z_{2,j},\, \lambda_j-\lambda_j^{-1})\cdot(a,-d,-b)=0
\quad\forall j=1,\dots,n .
\]
That is, the linear map $h:\C^3\to\C^n$ given by
\[
M=\begin{pmatrix}
z_{1,1}& z_{2,1}& \lambda_1-\lambda_1^{-1}\\
\vdots&\vdots&\vdots\\
z_{1,n}& z_{2,n}& \lambda_n-\lambda_n^{-1}
\end{pmatrix}
\]
has a non-trivial kernel, i.e.\ $\operatorname{rank}M<3$.

Conversely, recall that $w:=(\lambda_j-\lambda_j^{-1})_j\neq0$, since
$\lambda_j\neq\pm1$ for some $j$. Suppose $\operatorname{rank}M<3$ and take
$(a,-d,-b)\neq0$ in the kernel. If $a=0$, then $d\,z_2=-b\,w$. If also
$d=0$, then $b\neq0$ and $w=0$, a contradiction; so $d\neq0$ and
$z_2\in\C\,w$. Hence $\rho_2$ is conjugate to a diagonal representation,
which contradicts non-abelianity. The case $d=0$ is symmetric
($z_1\in\C\,w$) and contradicts the non-abelianity of $\rho_1$. Hence
$ad\neq0$, and $P=\begin{pmatrix}a&b\\0&d\end{pmatrix}$ conjugates $\rho_1$
to $\rho_2$.

Therefore $\rho_1\sim\rho_2$ iff $\operatorname{rank}M<3$, i.e.\ iff all
$3\times3$ minors of $M$ vanish. (If $n<3$ there are no such minors and the
condition is empty.) The ideal $I$ generated by these minors is finitely
generated and gives a finite set of polynomial relations characterizing
equivalent representations. This shows that $\mathcal{X}_\varphi(G)$ is
defined by a finitely generated ideal.
\end{proof}

\section{Properties of the Reidemeister torsion $\tau_G$ and the defect $d_G$} \label{sec:tap}

Let $G$ be a finitely presented group. %If a representation $\rho \in R(G)$ is \emph{decomposable} as $\rho=\rho_1 \oplus \rho_2$
%then
%$$
%C_*^{\rho}\left(X ; \C\left[t^{ \pm 1}\right]\right)=C_*^{\rho_1}\left(X ; \C\left[t^{ \pm 1}\right]\right) \oplus C_*^{\rho_2}\left(X ; \C\left[t^{ \pm 1}\right]\right)
%$$
%and hence
%$ \tau_{X}(\rho)=\tau_{X}(\rho_1) \tau_{X}(\rho_2)$. 

\subsection{Divisibility of torsions}\label{sub:div}
For any reducible representation $\rho \in R(G)$ 
with one-dimensional invariant subspace $V\subset\C^2$, consider the restriction to $V$:
$$\rho_V:G\xlongrightarrow[]{\rho} \rho(G) \longtwoheadrightarrow \GL_1(V)=\C^*.$$ 
% Up to conjugation, one can write $\rho(x_i)=\begin{pmatrix}
 %                        \lambda_i & b_i \\
  %                       0 & \lambda_i^{-1}
   %                      \end{pmatrix}$ for any $x_i$ generator of $G$.
We denote the multiplicative inverse $\rho^{-1}_V$.
If the representation $\rho$ is decomposable, $\rho=\rho_V \oplus \rho_V^{-1}$, then by multiplicativity of the torsion, one has 
$\tau_{G}(\rho) =
\tau_{G}(\rho_V)
\tau_{G}(\rho_V^{-1})$. In general, this is no longer true, and $\tau_{G}(\rho)$ only divides the product.

\begin{thm}\label{prop:divisibility_curves_torsion}
 Let $\rho \in R(G)$ be a reducible representation, and $V$ a one-dimensional invariant subspace.
    If $H_1^{\rho_V^{\pm 1}}(G, \C[t^{\pm 1}])$ are torsion and $\rho_V$ does not factor through $\varepsilon$,
then $$
\tau_{G}(\rho_V)\, \big| \,
\tau_{G}(\rho) \, \big| \,
\tau_{G}(\rho_V)
\tau_{G}(\rho_V^{-1}).
$$
\end{thm}

\begin{comment}

\begin{lemma}
\label{prop-reducible}
Let $\rho \in R(G)$ be a reducible representation, and $V$ a one-dimensional invariant subspace. The following divisibilty hold
$$
\Delta^1_{G}(\rho_V) \, \big| \,
\Delta^1_{G}(\rho) \, \big| \,
\Delta^1_{G}(\rho_V)
\Delta^1_{G}(\rho^{-1}_V).
$$   
\end{lemma}

\end{comment}

The following will be useful for the proof of Theorem \ref{prop:divisibility_curves_torsion}.

\begin{prop}\label{prop:ses-tau}
Let $\rho$ be a reducible representation, and $V$ be a one-dimensional invariant subspace. There is a short exact sequence of chain complexes of $\C[t^{\pm 1}]$-modules:
    $$
    0\rightarrow C_*^{\rho_V}(X_P; \C[t^{\pm 1}]) \rightarrow C_*^{\rho}(X_P; \C[t^{\pm 1}]) \rightarrow C_*^{\rho_V^{-1}}(X_P;\C[t^{\pm 1}]) \rightarrow 0.
    $$
  %  Therefore $\tau_{G}(\rho)=\tau_{G}(\rho_V)\tau_{G}(\rho_V^{-1})\tau(\mathcal{H})$.
\end{prop}

\begin{proof}
Consider $\mathbb{C}^2$ as a $\mathbb{C}[G]$-module via $\rho$. 
Write $W=\C^2/V$ such that, for all $x \in G$, $\rho(x)=A_x=\left(\begin{array}{cc}
\lambda_x & b_x \\
0 & \lambda_x^{-1}
\end{array}\right)$.
Let $(a,b)$ be in $\mathbb{C}^2$, and $P:\C^2 \stackrel{P} \longrightarrow W$ be the projection.
One has $A_x \, (a,b)= (\lambda_x a +b_x b,\lambda_x^{-1}b)$ and $P \, A_x \, (a,b)= \lambda_x^{-1} b$. Hence $V$ is the kernel of $P$.
It follows that there is  a short exact sequence of $\C[G]$-modules 
   \begin{equation} \label{short}
   0\longrightarrow V \longrightarrow \C^2 \stackrel{P} \longrightarrow W \longrightarrow 0.
   \end{equation}
Tensoring with $\C[t^{\pm 1}]$, on which $G$ acts through $\varepsilon$,%Let $\phi: \C[G] \rightarrow \C(t)$ be defined by $\phi(x)=t^{\varepsilon(x)}$, where $\phi$ acts trivially and factors through $\varepsilon$.
the sequence \eqref{short} induces a sequence of $\C[G]$-modules:
$$
   0\rightarrow \C[t^{\pm 1}]\otimes V \rightarrow\C[t^{\pm 1}]\otimes \C^2 \rightarrow \C[t^{\pm 1}]\otimes W \rightarrow 0.
$$
Since $C_*(\tilde{X_{\mathcal{P}}}; \C)$ is free over $\C[G]$,
we get a short exact sequence of $\C[t^{\pm1}]$-modules
$$\begin{aligned}
   0\rightarrow \left(\C[t^{\pm 1}]\otimes V\right) \otimes_{\C[G]} C_*(\tilde{X}; \C) \rightarrow \left(\C[t^{\pm 1}]\otimes \C^2\right) \otimes_{\C[G]} C_*(\tilde{X}; \C) \rightarrow \\ \left(\C[t^{\pm 1}] \otimes W\right) \otimes_{\C[G]} C_*(\tilde{X}; \C) \rightarrow 0.
\end{aligned}$$
%from where one gets from the multiplicativity of the torsion that $$\tau_{G}(\rho)=\tau_{G}(\rho_V)\tau_{G}(\rho_V^{-1})\tau(\mathcal{H}).$$
\end{proof}

\begin{lemma}\label{lem:Delta_0}
Let $\rho \in R(G)$ be a reducible representation with one-dimensional invariant subspace $V\subset\C^2$. If $\rho_V$ does not factor through $\varepsilon$, then $H_0^{\rho}(G; \C[t^{\pm 1}])=H_0^{\rho_V}(G; \C[t^{\pm 1}])=H_0^{\rho_V^{-1}}(G; \C[t^{\pm 1}])=0$.
In particular $\Delta^0_G(\rho)=\Delta^0_G(\rho_V)=\Delta^0_G(\rho_V^{-1})=1$.
\end{lemma}

\begin{proof}
Let $\chi:G\to\C^*$ be a character. In the complex $C_*^{\chi}(X_{\mathcal P};\C[t^{\pm1}])$, the boundary map $C_1^{\chi}\to C_0^{\chi}=\C[t^{\pm1}]$ sends the $i$-th basis element to $\chi(x_i)t^{\varepsilon(x_i)}-1$. Hence $H_0^{\chi}(G;\C[t^{\pm1}])\neq0$ if and only if these Laurent polynomials have a common root $s\in\C^*$, that is, $\chi(x_i)=s^{-\varepsilon(x_i)}$ for $i=1,\dots,n$. Since $x_1,\dots,x_n$ generate $G$, this means $\chi=s^{-\varepsilon}$, that is, $\chi$ factors through $\varepsilon$. We have that, $\rho_V^{-1}$ factors through $\varepsilon$ if and only if $\rho_V$ does, hence $H_0^{\rho_V^{\pm1}}(G;\C[t^{\pm1}])=0$. By Proposition~\ref{prop:ses-tau}, there is an exact sequence
$$H_0^{\rho_V^{-1}}(G;\C[t^{\pm1}])\rightarrow H_0^{\rho}(G;\C[t^{\pm1}])\rightarrow H_0^{\rho_V}(G;\C[t^{\pm1}]),$$
hence $H_0^{\rho}(G;\C[t^{\pm1}])=0$. Consequently, $\Delta^0_G(\rho)=\Delta^0_G(\rho_V)=\Delta^0_G(\rho_V^{-1})=1$.
\end{proof}

\begin{proof}[Proof of Theorem~\ref{prop:divisibility_curves_torsion}]
Suppose that $G$ has the finite presentation 
$G=\left\langle x_1,\ldots, x_n : r_1,\ldots,r_m \right\rangle$, with $m\geq n-1$. Since $\rho$ is reducible, up to conjugation, we write for all $i=1,\ldots,n$: 
$$\rho(x_i)=
\begin{pmatrix}
\lambda_i & b_i \\
0 & 1/\lambda_i \\
\end{pmatrix}.$$
Let $A_G(\rho)$ be the Alexander matrix of $(G,\rho,\varepsilon)$. 
Denote by $\tilde A_{G}(\rho)$ the matrix obtained from $A_{G}(\rho)$ by
removing two columns (corresponding to the $i$-th block, assuming that $\det(\Phi(x_i-1)) \neq 0$). 
Let $A_G(\rho_V)$ and $A_G(\rho_V^{-1})$ be the Alexander matrices of $\rho_V$ and $\rho_V^{-1}$ and 
$\tilde A_G(\rho_V)$ and $\tilde A_G(\rho_V^{-1})$ be obtained by removing one column (for simplicity 
we may assume that the $i$-th has been removed in both matrices). We may assume,
after re-arranging rows and columns that $\tilde A_{G}(\rho)$ is a block matrix
$$\tilde A_{G}(\rho)=
\left(
\begin{array}{c c}
\tilde A_G(\rho_V) & B(t) \\ %\hline
0 & \tilde A_G(\rho_V^{-1})
\end{array}
\right),$$
where $B(t)$ has size $m \times (n-1)$.
%Let $M^1_{G}(\rho)$ be the generator of the first Fitting ideal of  $A_{G}(\rho)$.
%One has $\Delta^1_{G}(\rho)=\gcd\left(M^1_{G}(\rho),\dots, M^{n+1}_{G}(\rho)\right)$
%and 
%$\Delta^1_{G}(\rho_V)=\gcd\left(M^1_{G}(\rho_V),\dots, M^{n+1}_{G}%(\rho_V)\right)$
%Since $M^1_{G}(\rho)$ is the generator of the first Fitting ideal $F_1$ of $A_{G}(\rho)$, that is, greatest common divisor of the minors of maximal size of $A_{G}(\rho)$ and $m>n+1$, the minors $\mathfrak{m}_{I,J}$ involved contain all columns. Since $J$ is hence fixed, we will use notation $\frak m_{I_1+I_2}$ where $I_1$ (resp. $I_2$) denotes the rows from the upper (resp. bottom) blocks.
%By Theorem \ref{thm:wada}, $\Delta^1_{G}(\rho)$ is the greatest common divisor of 
Consider the ideal generated by all minors of size $2(n-1)$ of $\tilde A_{G}(\rho)$, and denote by $Q_i(\rho)$ 
the gcd of these minors. Since $m\geq n-1$, such minors are the determinant of a submatrix containing all the columns of $\tilde A_{G}(\rho)$. We denote by $\mathfrak{m}_{I_1+I_2}$ the minor obtained by choosing rows 
from the upper (resp. bottom) blocks with corresponding indices in $I_1$ (resp. $I_2$).

\begin{enumerate}
\item\label{minors-1}
If $|I_1|<|I_2|$, then every summand in $\mathfrak{m}_{I_1+I_2}$ contains a product of $I_2\geq n$ 
factors from the bottom blocks of $\tilde A_{G}(\rho)$, in particular, it contains a zero factor. 

Hence $\mathfrak{m}_{I_1+I_2}=0$ and the only non-zero $\mathfrak{m}_{I_1+I_2}$ verify $|I_1|\geq |I_2|$.

\item\label{minors-2} 
If $|I_1|>|I_2|$. Denote by $Q_i(\rho_V)$ the gcd of $(n-1) \times (n-1)$ minors of 
$\tilde A_G(\rho_V)$ (obtained from $\tilde A_G(\rho_V)$ after removing the $i$-th column), then 
$Q_i(\rho_V)$ divides~$Q_i(\rho)$.

\item\label{minors-3} 
If $|I_2|=|I_1|=n-1$. In this case $\mathfrak{m}_{I_1+I_2}=\bar {\mathfrak{m}}_{I_1}\bar{\mathfrak{m}}_{I_2}$, 
where $\bar {\mathfrak{m}}_{I_1}$ (resp. $\bar {\mathfrak{m}}_{I_2}$) is a maximal minor of $\tilde A_{G}(\rho_V)$
(resp. $\tilde A_{G}(\rho_V^{-1})$) containing rows with indices in $I_1$ (resp. $I_2$). Indeed the minor 
$\mathfrak{m}_{I_1+I_2}$ is the determinant of a block matrix $A_{I_1+I_2}=\left(\begin{array}{c|c}
                         A_{I_1}  & B_{I_1} \\ \hline 
                         0  & \bar A_{I_2}
                         \end{array}\right)$,
where $\det(A_{I_1})=\bar{\mathfrak{m}}_{I_1}$ and 
$\det(A_{I_2})=\bar{\mathfrak{m}}_{I_2}$.
Since $I_1$ (resp. $I_2$) runs over all possible choices for $n-1$ rows, then the greatest common divisor of all minors with $|I_2|=|I_1|$ equals $Q_i(\rho_V) Q_i(\rho^{-1}_V)$.
\end{enumerate}
We have then shown that
$$ Q_i(\rho_V) \, \big| \, Q_i(\rho) \, \big| \, Q_i(\rho_V)Q_i(\rho^{-1}_V).$$
Moreover, 
$$\det(\Phi_{\rho}(x_i-1))= \Phi_{\rho_V}(x_i-1) \Phi_{\rho_V^{-1}}(x_i-1),$$
and hence $\tau_G(\rho)$ divides $\tau_G(\rho_V) \tau_G(\rho_V^{-1})$.

Finally, for the left side of the divisibility, from Lemma~\ref{lem:Delta_0} one has $\tau_G(\rho_V^{\pm1})=\Delta^1_G(\rho_V^{\pm1})$ and $\tau_G(\rho)=\Delta^1_G(\rho)$, since $\rho_V$ does not factor through $\varepsilon$. In particular $\tau_G(\rho_V^{\pm1}),\tau_G(\rho)$ are Laurent polynomials.

By \eqref{minors-1} and \eqref{minors-2} applied to every index $i$, and Theorem~\ref{thm:wada},
$$\tau_G(\rho_V)\,\big|\,\tau_G(\rho)\Phi_{\rho_V^{-1}}(x_i-1),$$

for any such $i$. Note that $\det(\Phi(x_i-1))\neq 0$ is assumed earlier, hence $\Phi_{\rho_V^{-1}}(x_i-1) \neq 0$.

But, $\Phi_{\rho_V^{-1}}(x_i-1)$ are generators of $H_0^{\rho_V^{-1}}(G; \C[t^{\pm 1}])$ which vanishes from Lemma~\ref{lem:Delta_0}. Hence, $\gcd(\Phi_{\rho_V^{-1}}(x_i-1))=1$. We obtain that, $$\tau_G(\rho_V)\,\big|\,\tau_G(\rho).$$

\end{proof}

\begin{prop}\label{cor:divisibility-knots}
   Let $\varphi$ be an admissible character. Suppose that $G$ has deficiency~1. Then the torsion $\tau_G$ is constant on $\mathcal R_{\varphi}(G)$, (and on $\mathcal{X}_\varphi(G))$.
    In particular, the following equality holds
\begin{equation*}
\label{eq:DeltaProduct}
\tau_{G}\left(\rho\right)=\tau_{G}\left(\varphi\right)\tau_{G}\left(\varphi^{-1}\right).
\end{equation*}
\end{prop}
\begin{proof}
Note that $H_1^{\rho_V^{\pm 1}}(G, \C[t^{\pm 1}])$ satisfies the hypothesis of Theorem~\ref{prop:divisibility_curves_torsion}.
Following its proof and since the group has deficiency~$1$, the Alexander matrix is a square matrix. Hence  $\Delta^1_{G}$ is the determinant of the minor described in~\eqref{minors-3}.
\end{proof}

\begin{rem}
\label{rem:KnotDefect}
The group of any link complement in $\mathbb{S}^3$ has deficiency 1. By Proposition \ref{cor:divisibility-knots}, the 
torsion of the link twisted by any reducible representation decomposes as the product of abelian torsions.
\end{rem}

\subsection{The defect of $\tau_G$}\label{subs:calc_d}
In this section, we fix an epimorphism $\varepsilon : G \rightarrow \mathbb{Z}$ such that $H^{\rho_V^{\pm1}}_1(G;\mathbb{C}[t^{\pm 1}])$ is a torsion module and $\rho_V$ does not factor through $\varepsilon$.

\begin{defn} \label{def:defect}
For any reducible non-abelian representation $\rho$ in $\mathcal{R}_\varphi(G)$,
     the \emph{defect} of $\tau_G(\rho)$ is
     $$
     d_{G}(\rho)=\frac{\tau_{G}(\rho_V)\tau_{G}(\rho_V^{-1})}{ \tau_{G}(\rho)}\in \C(t)^*/ \{ut^k\}.
     $$
\end{defn}

\begin{rem}\label{rem:defect}
    By Theorem~\ref{prop:divisibility_curves_torsion} $d_{G}(\rho)$ is a polynomial and if $\rho_V$ doesn't factor through $\varepsilon$, $d_{G}(\rho)$ divides $\tau_{G}(\rho_V^{-1}).$
    Since $\tau_{G}(\rho)$ is invariant under conjugation, $d_{G}(\rho)$ is a function on $\mathcal{X}_\varphi(G).$

    For the sake of simplicity and unless otherwise stated, the defect $d_G(\rho)$ will refer to the canonical form as a monic polynomial with non-zero independent term.
\end{rem}

The torsion of the chain complex of Proposition~\ref{prop:ses-tau} will allow to calculate $d_G$. From now on, the symbol $a\eqmap{\cdot}b$ refers to $a,b\in\mathbb{C}[t^{\pm 1}]$ being equivalent, that is if $a=ub$ for some unit $u\in\mathbb{C}[t^{\pm 1}]$.

\begin{prop} \label{prop:tau-d}
Let $\mathcal{H}$ be the long exact sequence in homology induced by the short sequence of $\C(t)$-complexes of Proposition~\ref{prop:ses-tau}.
  If $ H_1^{\rho_V^{\pm1}}(G; \C[t^{\pm 1}])$ is torsion, then   $$\displaystyle{d_G(\rho)\eqmap{\cdot}\tau(\mathcal{H})^{-1}}.$$
  In particular, if the deficiency of $G$ is $1$, then $d_G(\rho)=1$.
\end{prop}

\begin{proof}
    By hypothesis, $ H_1^{\rho_V}(X; \C[t^{\pm 1}])$ is a torsion $\C[t^{\pm 1}]$-module. The exact sequence of Proposition~\ref{prop:ses-tau} after tensoring with $\C(t)$ induces $\mathcal{H}$. This gives the acyclic chain complex of $\C(t)$-vector spaces:
 $$
    0\rightarrow H_2^{\rho_V}(X; \C(t)) \rightarrow H_2^{\rho}(X; \C(t)) \rightarrow H_2^{\rho_V^{-1}}(X; \C(t)) \rightarrow 0.
$$

By the multiplicativity of the Reidemeister torsion one gets immediately that $$
\tau_G(\rho)=\tau_G({\rho_V})
\tau_G({\rho_V^{-1}})
\tau(\mathcal{H}) \Rightarrow d_G(\rho)=\tau(\mathcal{H})^{-1}.
$$

If $G$ has deficiency $1$ then the three complexes of Proposition~\ref{prop:ses-tau} are acyclic and hence 
$\tau_G(\rho)=\tau_G({\rho_V})\tau_G({\rho_V^{-1}})$, or $d_G(\rho)=1$.
\end{proof}

%Also $\chi(X)=\rank H_2^{\rho}(X; \C(t))$. But $X$ is by construction a CW-complex with one $0$-cell, $n$ many $1$-cells and $m$ many $2-$cells.
%One gets $\chi(X)=1-n+m=1-def(G)=\rank H_2^{\rho}(G; \C(t))$.
%In particular if $G$ is of deficiency $1$, then $\tau(\mathcal{H)}=1$.

Let $A_G(\rho)$ (resp. $A_G(\rho_V)$ and $A_G(\rho_V^{-1})$) 
be the Alexander matrix of $\rho$ (resp. $\rho_V$ and $\rho_V^{-1}$). 

We start by describing a basis of $H_2^{\rho}(X; \C(t))$.
By Proposition \ref{prop:boundary}, after tensoring by $\C(t)$, the matrix $A_G(\rho)$ is a matrix for the boundary map $\partial_1$, and $H_2^{\rho}(X; \C(t))$ is the kernel of $\partial_1$.
After performing row and column transformations, we may suppose that $A_{G}(\rho)$ has the following form. 
\begin{comment}
$$A_{G}(\rho) =\left(\begin{array}{c|c}
\begin{array}{cccc}
p_1 & 0 &\dots &0 \\ 0 &  p_2&& \\ \vdots&& \ddots& \\ 0&&& p_{n-1}
\\ \hline
0 &\dots&&0\\
\vdots&&&\\
0&\dots&&0
\end{array} & \begin{array}{cccc}
b_{11} & b_{12} &\dots & b_{1{(n-1)}} \\ b_{21} &  b_{22}&\dots&b_{2{(n-1)}} \\ \vdots&\vdots& \dots&\vdots \\ b_{({n-1})1} & b_{{(n-1)}2} &\dots & b_{{(n-1)}{(n-1)}}
\\ \hline
c_{11} & c_{12} &\dots & c_{1({n-1})} \\ c_{21} &  c_{22}&\dots&c_{2({n-1})} \\ \vdots&\vdots& \dots&\vdots \\ c_{d1} & c_{d2} &\dots & c_{d({n-1})}
\end{array}\\ \hline
0 & \begin{array}{cccc}
q_1 & 0 &\dots &0 \\ 0 &  q_2&& \\ \vdots&& \ddots& \\ 0&&& q_{n-1}
\\ \hline
0 &\dots&&0\\
\vdots&&&\\
0&\dots&&0
\end{array}
\end{array}
\right),$$
\end{comment}

\begin{equation}\label{arr:AG}
A_G(\rho)=
\left(
\begin{array}{cccc|cccc}
p_1 & 0 & \cdots & 0
    & b_{11} & b_{12} & \cdots & b_{1,n-1}\\
0 & p_2 & \ddots & \vdots
    & b_{21} & b_{22} & \cdots & b_{2,n-1}\\
\vdots & \ddots & \ddots & 0
    & \vdots & \vdots & \ddots & \vdots\\
0 & \cdots & 0 & p_{n-1}
    & b_{n-1,1} & b_{n-1,2} & \cdots & b_{n-1,n-1}\\
\hline
0 & \cdots & \cdots & 0
    & c_{11} & c_{12} & \cdots & c_{1,n-1}\\
\vdots & & & \vdots
    & \vdots & \vdots & \ddots & \vdots\\
0 & \cdots & \cdots & 0
    & c_{d1} & c_{d2} & \cdots & c_{d,n-1}\\
\hline
0 & \cdots & \cdots & 0
    & q_1 & 0 & \cdots & 0\\
\vdots & & & \vdots
    & 0 & q_2 & \ddots & \vdots\\
\vdots & & & \vdots
    & \vdots & \ddots & \ddots & 0\\
0 & \cdots & \cdots & 0
    & 0 & \cdots & 0 & q_{n-1}\\
\hline
0 & \cdots & \cdots & 0
    & 0 & \cdots & \cdots & 0\\
\vdots & & & \vdots
    & \vdots & & & \vdots\\
0 & \cdots & \cdots & 0
    & 0 & \cdots & \cdots & 0
\end{array}
\right).
\end{equation}
where $d=m-(n-1)$. 

Let $C=(c_{jk})$ the $d\times (n-1)$ submatrix of $A_G(\rho)$  from~\eqref{arr:AG}. Consider the $m\times (n-1)$ matrix 
$\tilde A_G(\rho)=
\left(\begin{array}{c}
         C  \\
        \diag(q_1 \ldots q_{n-1})  
    \end{array}\right)$
and denote by $\delta$ a generator of the Fitting ideal $F_0\subset\mathbb{C}[t^{\pm 1}]$ generated by the maximal minors of $\tilde A_G(\rho)$. The deficiency $d_G(\rho)$ can be obtained as follows.

\begin{prop}\label{prop:defect-form}
Let $\rho \in \mathcal{R}_G$ be a non-abelian reducible $\SL_2(\mathbb{C})$ representation. Then 
    $$d_G(\rho)=\frac{q_1\cdot \ldots\cdot q_{n-1}}{\delta} \in \mathbb{C}[t^{\pm 1}],$$
for an appropriate $\delta$ as above.
\end{prop}

\begin{proof}

%Note that if the group presentation is minimal then $d=1-def(G).$
The kernel of $A_{G}(\rho)$ is spanned by the following vectors in the given basis of~$C_2^{{\rho}}$:

\begin{flalign*}
u_1&=
\Bigl(
0_{n-1}\,\Big|\,
\bar q,\ldots,\bar q\,\Big|\,
-\!\sum_{i=1}^{d}c_{i1}\frac{\bar q}{q_1},
\ldots,
-\!\sum_{i=1}^{d}c_{i,n-1}\frac{\bar q}{q_{n-1}}
\,\Big|\,
0_d
\Bigr),\\
u_2&=
\Bigl(
0_{n-1}\,\Big|\,
0,\bar q,\ldots,\bar q\,\Big|\,
-\!\sum_{i=2}^{d}c_{i1}\frac{\bar q}{q_1},
\ldots,
-\!\sum_{i=2}^{d}c_{i,n-1}\frac{\bar q}{q_{n-1}}
\,\Big|\,
0_d
\Bigr),\\
&\hspace{3em}\vdots\\
u_d&=
\Bigl(
0_{n-1}\,\Big|\,
0,\ldots,0,\bar q\,\Big|\,
-c_{d1}\frac{\bar q}{q_1},
\ldots,
-c_{d,n-1}\frac{\bar q}{q_{n-1}}
\,\Big|\,
0_d
\Bigr),\\[1ex]
v_1&=\bigl(0_{n-1}\mid 0_d\mid 0_{n-1}\mid 1,0,\ldots,0\bigr),\\
v_2&=\bigl(0_{n-1}\mid 0_d\mid 0_{n-1}\mid 0,1,0,\ldots,0\bigr),\\
&\hspace{3em}\vdots\\
v_d&=\bigl(0_{n-1}\mid 0_d\mid 0_{n-1}\mid 0,\ldots,0,1\bigr).
\end{flalign*}
where
$\bar q=\prod_{i=1}^{n-1}q_i=\Delta^1_G(\rho_V^{-1})$, and the blocks have respectively size $n-1,\ d,\ n-1$ and $d$.
The left kernel of the matrix $A_{G}(\rho_V)$ (resp. $A_{G}(\rho_V^{-1})$) is spanned by the vectors $v'_i= v''_i=(0_{n-1}, e_i)$, for $i=1,\dots,d$
in the basis of~$C_2^{{\rho_V}}$.

    Recall that $$
\tau (\mathcal{H}_*;c,h)=\left[h_2^\prime \tilde{h}^{\prime\prime}_{2} \mid h_2\right]^{(-1)^{2+1}},
$$
since $\mathcal{H}_*$ is an acyclic based chain complex. Note that  $h_2'$ is a basis of the image under  $H_2^{\rho_V}(G; \C(t)) \rightarrow H_2^{\rho}(G; \C(t))$  of $\langle v_1^\prime, \dots, v_d^\prime\rangle$, and $\tilde{h}_2^{\prime\prime}$ is a lift of $\langle v_1^{\prime\prime}, \dots, v_d^{\prime\prime}\rangle$ through the map $H_2^{\rho}(G; \C(t)) \rightarrow H_2^{\rho_V^{-1}}(G; \C(t)) \rightarrow 0$.

Let's first calculate $h_2$ which is a basis of the $\C[t^{\pm 1}]$-module $H_2^{\rho_V}(G; \C[t^{\pm 1}])$ of vectors of the kernel with entries in $\C[t^{\pm 1}]$. A vector of the kernel is determined by its second block $x\in\C(t)^d$ and its fourth block $y\in\C(t)^d$, its third block being
$$\Bigl(-\sum_{i=1}^{d}x_ic_{i1}\frac{1}{q_1},\ldots,-\sum_{i=1}^{d}x_ic_{i,n-1}\frac{1}{q_{n-1}}\Bigr).$$
Hence it has entries in $\C[t^{\pm1}]$ if and only if $y\in\C[t^{\pm1}]^d$ and $x\in\Lambda$, where

$$\Lambda=\Big\{x\in\C[t^{\pm1}]^d \ :\ q_k \text{ divides } \sum_{i=1}^d x_ic_{ik} \text{ for } k=1,\dots,n-1\Big\}.$$
The second blocks of $u_1,\dots,u_d$ lie in $\Lambda$ and span $\bar q\,\C[t^{\pm1}]^d$, so $\Lambda$ is a free module of rank $d$. Let $\lambda_1,\dots,\lambda_d$ be a basis of $\Lambda$, and $w_j$ the vector of the kernel with second block $\lambda_j$ and fourth block $0_d$. Then $h_2=\langle w_1,\dots,w_d,v_1,\dots,v_d\rangle$.

Hence, in the basis $h_2^\prime \tilde{h}^{\prime\prime}_{2}=\langle e_1,...,e_{2d}\rangle$, the basis $h_2$ is given by

\begin{align*}
w_1
&= (\lambda_1 \mid 0,\ldots,0),\\
&\hspace{3em}\vdots\\
w_d
&= (\lambda_d \mid 0,\ldots,0),\\[1ex]
v_1
&= (0,\ldots,0 \mid 1,0,\ldots,0),\\
v_2
&= (0,\ldots,0 \mid 0,1,0,\ldots,0),\\
&\hspace{3em}\vdots\\
v_d
&= (0,\ldots,0 \mid 0,\ldots,0,1).
\end{align*}

So, the transition matrix between  $h_2^\prime\tilde{h}^{\prime\prime}_{2}$ and $h_2$ is the $2d\times 2d$ matrix

$$
h_2^\prime\tilde{h}^{\prime\prime}_{2}\mid h_2=\begin{pmatrix}
                       L & 0\\
                       0 & I_d
\end{pmatrix},
$$
where $L$ is the $d\times d$ matrix with rows $\lambda_1,\dots,\lambda_d$.

The determinant of this matrix is $\det L$, which is the order of $\C[t^{\pm1}]^d/\Lambda$. 
The map $x\mapsto\big(\sum_{i=1}^d x_ic_{ik}\big)_{k=1,\dots,n-1}$ identifies $\C[t^{\pm1}]^d/\Lambda$ 
with the submodule of $\bigoplus_{k=1}^{n-1}\C[t^{\pm1}]/(q_k)$ generated by the rows of $C$. 
The quotient of $\bigoplus_{k=1}^{n-1}\C[t^{\pm1}]/(q_k)$ by this submodule is presented by the matrix $\tilde A_G(\rho)$
%$\left(\begin{array}{c} C\\ \diag(q_1,\ldots,q_{n-1})\end{array}\right)$, 
so its order is $\delta$, and $\det L=\bar q/\delta$. This ends the proof since $\tau (\mathcal{H}_*;c,h)=\left[h_2^\prime \tilde{h}^{\prime\prime}_{2} \mid h_2\right]^{(-1)^{2+1}}$ and $d_G(\rho)\eqmap{\cdot}\tau(\mathcal{H})^{-1}$ by Proposition~\ref{prop:tau-d}.
\end{proof}

\section{The twisted-Alexander stratification of $\mathcal X_\varphi(G)$ }\label{subs:TAS}
In this section, we fix an epimorphism $\varepsilon : G \rightarrow \mathbb{Z}$ such that $H^{\rho_V^{\pm1}}_1(G;\mathbb{C}[t^{\pm 1}])$ is a torsion module and $\rho_V$ does not factor through $\varepsilon$.

\begin{defn}
\label{def:TAS}
Let $X$ be an algebraic variety and $f:X\to \C[t]$ be a map. Consider a stratification 
$$
X=\mathcal{F}_{-1}\supseteq \mathcal{F}_0\supseteq \mathcal{F}_1\supseteq \dots \supseteq \mathcal{F}_{n-1}\supseteq \mathcal{F}_{n}=\emptyset.$$

The map $f$ is \emph{locally constant} on $\mathcal F=\{\mathcal{F}_i\}$ if the restriction $f_{V_i}$ is constant on 
$V\setminus (V\cap \mathcal{F}_{i+1})$ for any irreducible component $V\subset \mathcal{F}_i$ and any $\mathcal{F}_i\in \mathcal F$. 
A locally constant map $f$ on $\mathcal F$ is \emph{upper} (resp. \emph{lower}) \emph{semi-continuous} if $f_{V_i}$ divides $f_{V_{i+1}}$ 
(resp $f_{V_{i+1}}$ divides $f_{V_{i}}$) for any irreducible components $\mathcal{F}_i\supseteq V_i \supset V_{i+1}\subset \mathcal{F}_{i+1}$.
\end{defn}

We are ready to prove our main result.

\begin{comment}
\begin{thm}\label{thm:constant}
\mbox{}
Let $\varphi$ be an admissible character with $\varphi^2\in V_1(G)$.
Consider the variety $\mathcal{X}_\varphi(G)$ of reducible non-abelian 
representations associated with $\varphi$, up to conjugation. Then there exists a finite stratification 
$$\mathcal{X}_\varphi\cong \PP(H^1(G,\C_{\varphi^2}))=
\mathcal{F}_{-1}\supseteq \mathcal{F}_0\supseteq \mathcal{F}_1\supseteq \dots \supseteq \mathcal{F}_n\supseteq \mathcal{F}_{n+1}=\emptyset$$ 
where each stratum $\mathcal{F}_i$ is a projective subvariety of $\mathcal{X}_\varphi$ and such that the function 
$d_{G}: \mathcal{X}_\varphi(G)\to \C[t^{\pm1}]$ is locally constant and lower semi-continuous.
\end{thm}
\end{comment}

\subsection{Proof of Theorem~\ref{thm:constant-intro}}
\begin{proof}
Let $\varphi$ be an admissible character with $\varphi^2\in V_1(G)$ and the corresponding representations $\rho_{\varphi,u}\in \mathcal{X}_G$ by Theorem~\ref{thm:conway}.
Consider $\Lambda:=\mathbb{C}[t^{\pm 1}][\underline{u}]$ the ring of polynomials in $N+1$ variables where $N=\dim H^1(G,\mathbb{C}_{\varphi^2})$ and $\underline{u}=(u_0,\dots,u_N)$ over the ring of Laurent polynomials. 
One can define the Fitting ideals $F_k:=F_k(\tilde A_G(\rho))$ on the matrix 
%$M=\left(\begin{array}{c} C\\ \diag(q_1,\ldots,q_{n-1})\end{array}\right)$ 
$\tilde A_G(\rho)$ defined above.
Note that $F_k$ is a homogeneous ideal in the variables $\underline{u}$, hence for every $\underline{a}=(a_0:\dots:a_N)\in\PP^N$ 
one has the localization $F_{k,\underline{a}}:=F_k\otimes\Lambda_{\underline{a}}$, which is naturally
an ideal in $\mathbb{C}[t^{\pm 1}]$ and thus $F_{0,\underline{a}}=(\delta_{\underline{a}})$ for some Laurent polynomial 
$\delta_{\underline{a}}\in\mathbb{C}[t^{\pm 1}]$. Given $\zeta\in\mathbb{C}^*$ consider the following projective subvariety 
$$
V_{k,\zeta}=V\left(F_k\otimes \frac{\Lambda}{(t-\zeta)}\right)\subset \PP^N.
$$
Note that $V_{k,\zeta}=\PP^N$ whenever $k<0$ by definition of Fitting ideals. Also by definition $F_{k}=1$ if $k\geq n$, hence $V_{k,\zeta}=\emptyset$. Otherwise, if $k\geq 0$, one has that $\underline{a}\in V_{k,\zeta}$ implies $(t-\zeta)^{k+1}|\delta_{\underline{a}}$. 
On the other hand, since $\bar q=q_1\cdots q_{n-1}\in F_{0,\underline{a}}$ for any $\underline{a}\in\PP^N$, one has that $\delta_{\underline{a}}|\bar q$ 
for any $\underline{a}\in\PP^N$. Consider $\zeta_1,\dots,\zeta_s$ the different non-zero roots of $\bar q$. 
For any integer $s$-tuple $I=(k_1,\dots,k_s)$ 
one can define $V_I=V_{k_1,\zeta_1}\cap \dots \cap V_{k_s,\zeta_s}$ and 
$$
\mathcal{F}_k:=\bigcup_{|I|=k} V_I,
$$
where $|I|=\sum k_i$. The subset $\mathcal{F}_k$ is a projective variety since it is a finite union of finite intersections of projective varieties.
Given two $s$-tuples $I,J\in\mathbb{Z}^{s}$, we say $I\leq J$ if the relation is true coordinatewise. Using this notation $V_I\supseteq V_J$ 
if $I\leq J$. Hence $\mathcal{F}_k\supseteq\mathcal{F}_{k+1}$. Also, $\mathcal{F}_{-1}=\mathbb{P}^N$ and $\mathcal{F}_{n}=\emptyset$ by construction. By Proposition~\ref{prop:defect-form}, 
$$d_G(\rho_{\varphi,\underline{a}})=\frac{\bar q}{\delta_{\underline{a}}}\in\mathbb{C}[t]$$
is a well-defined polynomial (see Remark~\ref{rem:defect}).
In order to prove that $d_G$ is locally constant, consider the Zariski open subset $U_I\subset V_I$ given as the complement 
of $V_J$ for all $I< J$. In that case, if $U_I$ is not empty, then 
$$d_G(U_I)=\frac{\bar q}{\prod_{I}(t-\zeta_i)^{k_i}}$$
for $\underline{a}\in U_I$. We denote this polynomial by $d_G(U_I)$. 
This also proves that $d_G(U_J)|d_G({U_I})$ if $I< J$, which shows that $d_G$ is lower semi-continuous.

\end{proof}

\section{Examples}\label{sec:ex}

\subsection{Non-trivial twisted-Alexander stratification}
\mbox{}

By Remark~\ref{rem:KnotDefect} and Proposition~\ref{prop:tau-d}, the twisted-Alexander stratification of a knot group is trivial. However, the following example shows that this is not true in general.

Let $G_n$ be the Artin group with $n>3$ generators $x_0,x_2,\dots,x_{n-1}$ associated with the Coxeter-Dynkin diagram 
of an $n$-gon with labels 3, that is, whose relations are of type 
$$x_ix_{i+1}x_i=x_{i+1}x_ix_{i+1},$$
where $i=0,\dots,n-1$ and subindices are understood cyclically, that is $x_i=x_0$ if $i=n$ and an extra relation
$$x_0x_{2}x_0=x_{2}x_0x_{2}.$$

\begin{figure}[H]
    \centering
    \begin{tikzpicture}[node distance=2.2cm, every node/.style={font=\sffamily}]

  \node (e1) [draw, circle, inner sep=2pt] {$x_1$};
  \node (e2) [draw, circle, right=of e1, inner sep=2pt] {$x_0$};
  \node (e3) [draw, circle, below=of e2, inner sep=2pt] {$x_3$};
  \node (e4) [draw, circle, left=of e3, inner sep=2pt] {$x_2$};
  
  \draw (e1) -- node[above] {$3$} (e2);
  \draw (e2) -- node[right] {$3$} (e3);
  \draw (e3) -- node[below] {$3$} (e4);
  \draw (e4) -- node[left] {$3$} (e1);
  \draw (e2) -- node[above] {$3$} (e4);
\end{tikzpicture}
    \caption{Coxeter-Dynkin diagram of $G_4$}
    \label{fig:Artin_ex}
\end{figure}
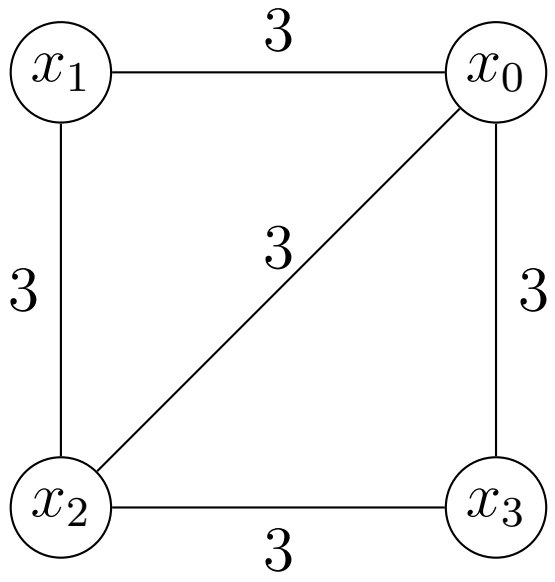
The (classical) Alexander polynomial of $G_n$ is 
$$\Delta_n(t)=(t^2-t+1)^{n-1}.$$
Consider $\xi$ a $12$-th root of unity and $\varphi$ the character in $\mathbb{T}_{G_n}$ defined by
$$(\varphi(x_0),\varphi(x_2),\dots,\varphi(x_{n-1}))=(\xi,\xi,\dots,\xi).$$
Note that the only eigenvalues of the $t$-action on the Alexander module are $\xi^2$ and $\xi^{-2}$. 
Both are roots of unity and the monodromy $t$ is quasi-unipotent.
Since $n>3$, $\xi^2$ is a root of $\Delta_n$ with multiplicity $n-1$ and $\varphi^2 \in V_{n-1}(G_n)$.

Since $\varphi$ is admissible, by Theorem~\ref{thm:conway}, the component $\mathcal X_\varphi(G_n)$ of the 
reducible representation variety $\mathcal X(G_n)$ induced by $\varphi$ is $(n-2)$-dimensional. Any 
$\rho_{\varphi,u}$ in $\mathcal X_\varphi(G_n)$ has the following canonical form up to conjugation:

$$(\rho(x_0),\rho(x_2),\dots,\rho(x_{n-1}))=\left(\begin{pmatrix}
                        \xi&  0\\
                         0 &\xi^{-1}
                  \end{pmatrix},\begin{pmatrix}
                        \xi&  u_1\\
                         0 &\xi^{-1}
                  \end{pmatrix},\dots,\begin{pmatrix}
                        \xi&  u_{n-1}\\
                         0 &\xi^{-1}
                  \end{pmatrix}\right)$$
and hence the morphism $u=[u_1:\dots:u_{n-1}]\mapsto \rho_{\varphi,u}$ is an isomorphism 
$\mathbb P^{n-2}\cong \mathcal X_\varphi(G_n)$.

A computation shows that $H_1^{\rho_{\varphi,u}}(G_n, \C[t^{\pm 1}])$ is torsion for any $u$.
The twisted-Alexander stratification is given as follows:
$$\mathcal{F}_0=\{u=[u_1:\dots:u_{n-1}]\in\mathcal{F}_{-1}=\mathbb P^{n-2}\mid u_{2i}=0, u_i=u_{i+2}, i=1,\dots,n-1\}.$$ 
In case $n$ is even, one has $\mathcal{F}_1\subsetneq \mathcal{F}_0$ and 
$$
\array{rcl}
\Delta_{G_n} & = &

\begin{cases}
\displaystyle p(t)^{n-2}(t^2+1)^{n-3}(t+i)^2 & \textrm{ if } u\in \mathcal{F}_{-1}\setminus \mathcal{F}_0,\\
\displaystyle p(t)^{n-2}(t^2+1)^{n-2}(t+i) & \textrm{ if } u\in \mathcal{F}_0,\\
%\displaystyle p(t)^{n-2}(t^2+1)^{n-1} & \textrm{ if } u\in B_0,\\
\end{cases}
\endarray
$$
where $p(t)=(t^2-\sqrt{3}t+1)=(t-\xi)(t-\xi^{-1})$.
Hence the defect can be described as
$$
\array{rcl}
d_{G_n}(\rho) & = &
\begin{cases}
\displaystyle (t-i)^2 & \textrm{ if } u\in \mathcal{F}_{-1}\setminus \mathcal{F}_0\\
\displaystyle (t-i) & \textrm{ if } u\in \mathcal{F}_0.\\
\end{cases}
\endarray
$$

\subsection{Non-admissible characters}
\label{ex-non-linear}
\mbox{}

This example shows that the admissibility condition 
used in Theorem~\ref{thm:conway} on the character being admissible is essential.

Consider the Artin group $G_{6,4}$ arising from a complete Coxeter-Dynkin hexagon-like graph with labels 4, 
that is, generated by $x_0,\dots,x_5$ and relations
\begin{equation}
\array{rcll}
(x_ix_{i+1})^2&=&(x_{i+1}x_i)^2\\
x_ix_j&=&x_jx_i & \textrm{ if } |j-i|>1
\endarray
\end{equation}
for $i,j\in \mathbb Z_6$ and the subindices are understood in~$\mathbb Z_6$.
In this case one can check that the trivial character has depth 6, that is, $\mathbf 1\in V_6(G_{6,4})$.
Note that $\varphi=(-1,-1,\dots,-1)$ is not an admissible character. We will see that Theorem~\ref{thm:conway}
does not hold. Any reducible representation $\rho_{\varphi,u}$ in $\mathcal X_\varphi(G_{6,4})$ has the following canonical form up to conjugation:
$$(\rho(x_0),\rho(x_1),\dots,\rho(x_5))=
\left(
\begin{pmatrix} -1 & 1\\ 0 & -1 \end{pmatrix},
\begin{pmatrix} -1 & u_1\\ 0 & -1 \end{pmatrix},\dots,
\begin{pmatrix} -1 & u_5\\ 0 & -1 \end{pmatrix}
\right)
$$
and hence $\mathcal X_\varphi(G_{6,4})$ is isomorphic to $\mathbb C^5$ and not $\mathbb P^5$. 

One could define an analogue to a twisted-Alexander stratification on $\mathcal X_\varphi(G_{6,4})$ as follows
$$
\array{l}
B_0=\{u=(u_1,\dots,u_5)\in\mathbb C^5\mid u_1=\dots=u_5=1\}, \\
B_2=\{u\in\mathbb C^5\mid (u_3-u_4)(u_1+u_2u_5)+(u_5-u_3)(u_2+u_1u_4)+(u_4-u_5)(u_3+u_1u_2)=0\},\\
B_{1,i}=\{u\in\mathbb C^5\mid u_j=1, i\neq j\}, 
B_{1,i,j}=\{u\in\mathbb C^5\mid u_i=u_j=1, u_k=u_l, k,l\notin \{i,j\}\},
B_1=\cup B_{1,i} \cup B_{1,i,j},
\endarray
$$
and 
$$
d_{G_{6,4}}(\rho)=
\begin{cases}
(t+1)^5 & \textrm{ if } u\notin B_2\\
(t+1)^4 & \textrm{ if } u\in B_2\setminus B_1\\
(t+1)^2 & \textrm{ if } u\in B_1\setminus B_0.\\
\end{cases}
$$

\subsection{Non-linear Alexander strata}
\mbox{}

In this example we consider a finitely presented group $G$ and an admissible character $\varphi$ on $G$ 
for which the component $\mathcal{X}_\varphi(G)$ admits a non-linear twisted-Alexander stratification.

Consider the group with the following presentation.
\begin{comment}
$$
G=\left\langle t, x_1,x_2,x_3,y_1,y_2 \middle| \ tx_kt^{-1}=x_k^{-1},\ \ [t,y_j]=[x_1,y_1][x_2,y_2]=[x_2,y_1][x_3,y_2]=1  \right\rangle
$$

for $k=1,2,3$ and $j=1,2$. 
%\textcolor{red}{Then $H_1(G;\Z)\cong\Z^3\oplus(\Z/2)^3$: the classes of $t,y_1,y_2$ are free and each $x_k$ has order $2$. Since the torsion subgroup is not cyclic, $G$ is not the fundamental group of the complement of a plane curve, affine or projective.}
%\textcolor{red}{Delete the red part if not needed.}

One can rewrite the group up to isomorphism with the following presentation
\end{comment}
$$
G=\left\langle z, x_1,x_2,x_3,y_1,y_2 \middle| \ x_k^2=z^2,\ \ [z,y_j]=[x_1z^{-1},y_1z^{-1}][x_2z^{-1},y_2z^{-1}]=[x_2z^{-1},y_1z^{-1}][x_3z^{-1},y_2z^{-1}]=1\right\rangle
$$
for $k=1,2,3$ and $j=1,2$. 

Consider the character in $\mathbb{T}_{G}$ defined by
$\varphi(g)=i=\sqrt{-1}$ for every generator in the given presentation. 

A representation $\rho_{\varphi,u}$ in $\mathcal X_\varphi(G)$ has the following canonical form up to conjugation:

$$
z\mapsto\begin{pmatrix}i&0\\0&-i\end{pmatrix},\qquad x_k\mapsto\begin{pmatrix}i&u_k\\0&-i\end{pmatrix},\qquad y_j\mapsto\begin{pmatrix}i&0\\0&-i\end{pmatrix}.
$$
and hence the morphism $u=[u_1:u_2:u_3]\mapsto [\rho_{\varphi,u}]$ is an isomorphism 
$\mathbb P^2\cong \mathcal X_\varphi(G)$. One obtains,

\begin{gather*}
%\tau_G(\varphi)=(t-i)^3(t+i),\qquad \tau_G(\varphi^{-1})=(t-i)(t+i)^3,\\
\tau_G(\varphi)\tau_G(\varphi^{-1})=(t^2+1)^4.
\end{gather*}

A computation shows that $H_1^{\rho_{\varphi,u}}(G, \C[t^{\pm 1}])$ is torsion for any $u$.
The twisted-Alexander stratification of $G$ is given as follows: $\mathcal{F}_{-1}=\mathbb P^2\cong\mathcal X_\varphi(G)$,
$$\mathcal{F}_0=\{u=[u_1:u_2:u_3]\in\mathcal{F}_{-1}\mid u_1u_3=u_2^2\}.$$ 
$$
d_G(\rho)=
\begin{cases}
(t-i)^2 & \textrm{ if } u\in \mathcal{F}_{-1}\setminus \mathcal{F}_0\\
(t-i) & \textrm{ if } u\in \mathcal{F}_0.\\
\end{cases}
$$
Thus the strata of $X_\varphi(G)$ are the smooth conic $\{u_1u_3=u_2^2\}$, 
where $d_G(\rho)=t-i$, and its complement, where $d_G(\rho)=(t-i)^2$.

\section*{Tool use}
This work was developed and written without the use of any artificial intelligence models.

SageMath/Python has been used throughout Section~\ref{sec:ex} for explicit computations of the invariants introduced in this work.

\bibliographystyle{amsplain}
\bibliography{references}

\end{document}